\ifdefined\XeTeXversion
  \RequirePackage{scrlfile}
  \PreventPackageFromLoading{breakurl}
\fi
\ifdefined\pdfminorversion
  \ifnum\pdfminorversion<7 \pdfminorversion=7\relax\fi
\fi
\documentclass[final,nohypdvips,hidelinks,onefignum,onetabnum]{siamart250211}

\usepackage{lipsum}
\usepackage{amsfonts}
\usepackage{graphicx}
\usepackage{epstopdf}
\usepackage{algorithmic}
\ifpdf
  \DeclareGraphicsExtensions{.eps,.pdf,.png,.jpg}
\else
  \DeclareGraphicsExtensions{.pdf,.eps}
\fi

\newsiamremark{remark}{Remark}
\newsiamremark{hypothesis}{Hypothesis}
\crefname{hypothesis}{Hypothesis}{Hypotheses}
\newsiamthm{claim}{Claim}
\newsiamremark{fact}{Fact}
\crefname{fact}{Fact}{Facts}

\headers{Learning Sparse Approximate Inverse Factors}{X. Wang, J. Chen, and J. Jiang}

\title{Learning Sparse Approximate Inverse Factors through Candidate Expansion and Pruning\thanks{This work is partially supported by the NSFC Major Research Plan - Interpretable and General Purpose Next-generation Artificial Intelligence (Nos. 92570001 and 92370205), NSFC grant 12501604, NSFC grant 12425113, the Basic Research Program of Jiangsu under Grant BK20253039 and Grant BK20250475, and Key Laboratory of the Ministry of Education for Mathematical Foundations and Applications of Digital Technology, University of Science and Technology of China, the Special Program Funding of the Graduate School of the University of Science and Technology of China.
}}

\author{Xinyi Wang\thanks{School of Mathematical Sciences and Suzhou Institute for Advanced Research, University of Science and Technology of China, China
  (\email{wxy321943220@mail.ustc.edu.cn}).} \and Jingrun Chen\thanks{School of Mathematical Sciences and Suzhou Institute for Advanced Research, University of Science and Technology of China, and Suzhou Big Data \& AI Research and Engineering Center, China (\email{jingrunchen@ustc.edu.cn}).} \and Jiamin Jiang\thanks{School of Artificial Intelligence and Data Science and Suzhou Institute for Advanced Research, University of Science and Technology of China, and Suzhou Big Data \& AI Research and Engineering Center, China
  (\email{jiaminjiang@ustc.edu.cn}). \textbf{Corresponding author.}}
}

\usepackage{amsopn}

\IfFileExists{ex_supplement.aux}{\externaldocument[][nocite]{ex_supplement}}{}

\usepackage{mathrsfs}
\usepackage{float}
\usepackage{booktabs, multirow, graphicx}
\usepackage{soul}
\sethlcolor{yellow}
\newif\ifshowrevisions
\showrevisionsfalse
\ifshowrevisions
  
\else
  
\fi
\begin{document}

\maketitle
\begin{abstract}
Sparse approximate inverse preconditioners can be applied in
parallel via sparse matrix--vector products. Selecting an effective
sparsity pattern remains challenging. A prescribed pattern may limit
approximation accuracy, whereas adaptive methods can incur
substantial setup costs through repeated pattern refinement and
local solves. We propose LearningFSAI, a framework for jointly
learning the sparsity pattern and coefficients of a sparse
approximate inverse factor. An architecture based on a graph neural network is designed
to select entries using Hard-Concrete gates from candidate
patterns generated by symbolic two-hop expansion or filtered
three-hop expansion. We train the network to reduce both the residual and the
energy error while controlling the fraction of retained entries.
We provide a spectral interpretation of the energy-error term and
derive a bound on the condition number of the preconditioned system
under uniform control of the energy error.
On the original test sets for four classes of elliptic problems, the pruned two-hop variant of LearningFSAI reduces the mean total time for setup and one solve by $61.2\%$--$73.7\%$
relative to adaptive FSAI. Shorter setup times account for
much of this reduction. The trained models generalize well to finer meshes without retraining and remain effective under shifts in the input
distribution. LearningFSAI achieves the lowest mean total time
for setup and solve on every test set.
\end{abstract}



\section{Introduction}
\label{sec:introduction}

The numerical solution of partial differential equations
frequently requires solving large sparse linear systems.
For symmetric positive definite systems, the practical value of
preconditioned conjugate gradients depends on both the reduction in
iteration count and the cost of constructing and applying the
preconditioner \cite{saad2003iterative}.
These considerations are particularly relevant on parallel
hardware, where data movement and computational dependencies
can be as important as the arithmetic work involved.
Factorized sparse approximate inverse preconditioners are attractive
in this setting because they can be applied using sparse
matrix--vector products with the factors, without triangular solves
\cite{bernaschi2016factored}.
Their performance nevertheless depends on how the factor
pattern balances approximation quality, storage, and the
cost of sparse operations \cite{janna2015fsaipack}.
The central design problem is therefore to construct
a sufficiently accurate inverse approximation within
a manageable sparsity budget.

Classical sparse approximate inverse (SPAI) and factorized
sparse approximate inverse (FSAI) methods address this
problem through algebraic approximation on selected
sparsity patterns.
For a prescribed sparsity pattern, the SPAI residual minimization
problem decomposes into independent least-squares problems, one per
column \cite{grote1997parallel}. Classical FSAI methods determine
the factor entries by solving independent local systems
\cite{kolotilina1993factorized, janna2015fsaipack}. Both
formulations allow the coefficients to be computed in parallel.
Related approximate inverse constructions use sparse
biconjugation and dropping to compute inverse factors \cite{benzi1996sparse},
with stabilization and ordering strategies addressing
robustness and fill \cite{benzi2000robust, benzi2000orderings, bridson1999ordering}.

Selecting the admissible positions is a separate and
important part of the construction.
Prescribed patterns based on matrix graphs and symbolic
powers provide an inexpensive way to introduce additional
couplings, as illustrated by the use of powers of sparsified
matrices in a priori pattern construction \cite{chow2000priori}.
Adaptive approaches use power information \cite{jia2009power}, dominant
residual components \cite{jia2017residual}, or factor-quality criteria to refine
the pattern \cite{janna2011adaptive}, while dropping strategies control the growth
of the approximation \cite{jia2013robust}.
Hardware-aware inverse patterns also account for memory
access and padding in sparse storage formats \cite{laut2024extending, xiong2026generating}.
In related incomplete-factorization methods, sparsifying
the matrix used for setup can reduce dependencies in
subsequent triangular solves \cite{ma2025sparsified}.
Parallel dynamic constructions and strategies for reducing
repeated local solves address the cost of pattern adaptation \cite{bernaschi2019dynamic, gao2022parallel, janna2015use},
while mixed-precision implementations provide additional
ways to reduce storage and application costs \cite{carson2023mixed}.
Nevertheless, the flexibility of adaptive patterns may
entail substantial setup work through candidate searches,
pattern updates, and repeated local solves.
Thus, setup cost remains an important consideration,
particularly when a preconditioner is used for only
a small number of right-hand sides.

The computational cost of classical preconditioning methods
has motivated the development of learning-based alternatives.
Neural preconditioning methods fall into two broad categories
according to the role of the network.
The network either acts directly as a preconditioner or
constructs an explicit preconditioner during setup.

In the first category, a neural network
approximates the action of the inverse through a learned
map $\mathcal{N}_\theta(v) \approx A^{-1}v$~\mbox{\cite{chen2025graph}}.
Kopani\v{c}\'akov\'a and Karniadakis~\mbox{\cite{zhang2024blending,kopanicakova2025deeponet}}
combine DeepONet with classical relaxation methods,
whereas Rudikov~et~al.~\mbox{\cite{rudikov2024neural}}
use a neural operator as a preconditioner for the
flexible conjugate gradient method.
Using a neural network directly as a preconditioner
requires good generalization to the vectors encountered
during iteration and incurs the cost of a network
evaluation at each preconditioning step.

In the second category, the network takes $A$
as input and constructs an explicit preconditioner during
setup~\mbox{\cite{li2023learning,hausner2023neural}}.
The resulting matrix or factors are reused throughout
the iterations without further network evaluations.
Graph neural networks (GNNs) can predict incomplete
Cholesky or LU factors through local message passing
on the sparsity graph of $A$~\mbox{\cite{gilmer2017neural,
li2023learning,trifonov2026learning,hausner2023neural,
hausner2024learning}}.
Applying these preconditioners requires triangular solves,
whose data dependencies limit parallel efficiency,
particularly on GPUs~\mbox{\cite{liu2016synchronization,
li2026learning}}.
These computational considerations motivate learning
sparse approximate inverses directly.
In either matrix or factored form, they can be applied
through sparse matrix--vector products, avoiding both
repeated network evaluations and triangular solves.

Existing approaches to learning sparse
approximate inverses typically prescribe the sparsity
pattern and learn only the corresponding numerical
coefficients.
Li, Wang, and \mbox{Jimack}~\mbox{\cite{li2024generative}}
use a prescribed mask to specify the admissible entries
of the approximate inverse.
Li~et~al.~\mbox{\cite{li2026learning}} adopt the sparsity
pattern of $A$ for the inverse factors, whereas
Brarda~et~al.~\mbox{\cite{brarda2026factored}} consider
higher-order sparsity patterns.
Although these approaches differ in their choice of
sparsity pattern, all three determine the pattern
independently of coefficient learning.
Prescribing the pattern in advance makes it difficult to
balance approximation accuracy and application cost.
A restrictive pattern may exclude important entries,
whereas a broader pattern may increase the cost of applying
the factor with little gain in accuracy.

LearningFSAI addresses this challenge by jointly predicting
which entries to retain and what coefficients to assign to
them. A graph neural network encodes the matrix graph and
then exchanges messages on a larger graph of candidate
factor positions. A value head predicts
coefficients, and a gate head selects positions using a continuous
relaxation during training~\cite{maddison2017the,louizos2018learning}.
The resulting sparse factor $G_\theta(A)$ defines the preconditioner
\begin{equation}
\label{eq:intro-learned-preconditioner}
M_\theta(A)=G_\theta(A)G_\theta(A)^T+\varepsilon I,
\qquad \varepsilon>0.
\end{equation}
The shift ensures positive definiteness even if the factor
is singular. We keep the factor fixed throughout each solve.

We propose a learning framework for constructing sparse
approximate inverse factors. The framework consists of two
main components.
The first is a learnable pruning strategy that adaptively
selects entries from an expanded candidate pattern and
jointly optimizes the sparsity pattern and numerical
coefficients of the inverse factor.
The second is a self-supervised training objective that
combines residual and energy-error minimization.
The energy-error term complements the residual term by
assigning relatively greater weight to error components
associated with small eigenvalues of $A$.
Both terms are evaluated on the preconditioner formed
from the pruned factor, thereby guiding pattern selection
and coefficient prediction.

The main contributions of this work are as follows.

\begin{enumerate}
\item We introduce a relative energy-error loss to complement residual
minimization and derive its spectral representation. If a constant
less than one bounds this loss for all nonzero solution probes, we
obtain a condition-number bound for the symmetrically
preconditioned operator. We also characterize the spectral
weighting
induced by Jacobi-filtered probes.

\item To the best of our knowledge, LearningFSAI is the first
framework to jointly learn the sparsity pattern and numerical
coefficients of a sparse approximate inverse factor.
In particular, we employ Hard-Concrete gates to enable
differentiable entry selection from an expanded candidate
pattern.

\item We construct expanded candidate patterns using symbolic
matrix powers and incorporate column-correlation features
motivated by classical adaptive SPAI methods, enabling the
learned factor to capture couplings beyond the sparsity
pattern of $A$.
\end{enumerate}

We evaluate LearningFSAI on reservoir diffusion, the pressure
Poisson problem for channel flow, anisotropic diffusion, and
heterogeneous diffusion. Across these four problem classes, the
pruned two-hop model reduces the mean GPU solve time by
$18.9\%$--$33.6\%$ relative to a network trained with the same
energy term on the original sparsity pattern of the matrix.
Keeping the trained parameters fixed within each class, we study
mesh refinement in all four classes and changes in the input
distribution in the three two-dimensional classes.
Such reuse allows a simulation to spread the cost of training
over a sequence of related linear systems.

The remainder of the paper is organized as follows.
Section~2 introduces the problem setting and the
factorized approximate inverse representation.
Section~3 presents the graph-based prediction framework,
candidate construction, and learned pruning.
Section~4 describes the training objective and its
mathematical interpretation.
Section~5 reports numerical comparisons, ablation experiments,
and tests on finer meshes and shifted input distributions.
Section~6 concludes with directions for future work.

\setlength{\abovedisplayskip}{6pt plus 4pt minus 3pt}
\setlength{\belowdisplayskip}{\abovedisplayskip}
\setlength{\belowdisplayshortskip}{4pt plus 4pt minus 2pt}

\section{Problem setting}
\subsection{Sparse approximate inverse}
\label{subsec:problem-setting}

We consider the sparse linear system
\begin{equation}
    Ax=b,
    \qquad
    A=A^{T}\in\mathbb{R}^{n\times n},
    \qquad
    v^{T}Av>0
    \quad \text{for all } v\in\mathbb{R}^{n}\setminus\{0\},
    \label{eq:linear-system}
\end{equation}
where $b\in\mathbb{R}^{n}$ is the prescribed right-hand side
and $x\in\mathbb{R}^{n}$ is the unknown solution.
For large-scale problems, Krylov subspace methods provide an
alternative to sparse direct solvers, whose factorization
costs may become substantial because of fill-in.
In particular, the conjugate gradient (CG) method is applicable
to the symmetric positive definite (SPD) system
\eqref{eq:linear-system}.
Its convergence depends on the spectral properties of $A$,
including its condition number and eigenvalue distribution \cite{saad2003iterative, kaporin1994new}.

Preconditioning seeks to improve these spectral properties
while keeping the additional computational cost moderate.
Let $M$ be an SPD approximation to $A^{-1}$.
The corresponding symmetrically preconditioned system is
\begin{equation}
    M^{1/2}AM^{1/2}y=M^{1/2}b,
    \qquad
    x=M^{1/2}y,
    \label{eq:symmetric-preconditioning}
\end{equation}
where $M^{1/2}$ denotes the symmetric positive definite square
root of $M$.
This formulation characterizes the operator governing preconditioned
CG (PCG). Implementing PCG does not require explicitly forming the
square root of the preconditioner.
An effective preconditioner improves the spectrum sufficiently
to offset its construction and application costs.
Common choices include diagonal scaling, incomplete Cholesky
factorization \cite{lin1999incomplete}, and algebraic multigrid \cite{xu2017algebraic}.
These methods differ in their setup requirements, memory
consumption, and the operations required for each application.

Sparse approximate inverse methods explicitly construct a sparse
matrix $M\approx A^{-1}$.
Once $M$ is available, applying the preconditioner to a residual
$r$ requires only the sparse matrix--vector product $Mr$.
This operation is well suited to parallel execution \cite{bell2009implementing} and avoids
the triangular solves required by incomplete Cholesky
preconditioners \cite{scott2023sparse}.
Although $A$ is sparse, its inverse is generally dense.
The objective is therefore to retain a limited set of entries
that provides an effective approximation for preconditioning.

A standard construction minimizes the Frobenius-norm residual
over a prescribed sparsity pattern \cite{grote1997parallel}.
Let
$\mathcal{S}\subseteq\{1,\ldots,n\}\times\{1,\ldots,n\}$
be the set of admissible nonzero positions, and define
\begin{equation}
    \begin{aligned}
        \mathcal{M}_{\mathcal{S}}
        &=
        \left\{
            M\in\mathbb{R}^{n\times n}:
            M_{ij}=0 \text{ whenever } (i,j)\notin\mathcal{S}
        \right\}, \\
        M_{\mathcal{S}}
        &=
        \operatorname*{arg\,min}_{M\in\mathcal{M}_{\mathcal{S}}}
        \|AM-I\|_{F}^{2},
    \end{aligned}
    \label{eq:spai-objective}
\end{equation}
where $I$ is the identity matrix and $\|\cdot\|_{F}$ denotes
the Frobenius norm.
Setting $\mathcal{S}_{j}=\{i:(i,j)\in\mathcal{S}\}$, we obtain one
independent least-squares problem per column,
\begin{equation}
    (m_{\mathcal{S}})_{j}
    =
    \operatorname*{arg\,min}_{\substack{
        m\in\mathbb{R}^{n}\\
        \operatorname{supp}(m)\subseteq\mathcal{S}_{j}
    }}
    \|Am-e_{j}\|_{2}^{2},
    \qquad j=1,\ldots,n,
    \label{eq:spai-columnwise}
\end{equation}
where $(m_{\mathcal{S}})_{j}$ is the $j$th column of
$M_{\mathcal{S}}$ and $e_j$ is the $j$th coordinate vector.
This separability also exposes parallelism during construction.
However, the formulation \eqref{eq:spai-objective} does not
guarantee that $M_{\mathcal{S}}$ is symmetric positive definite.
Its use with standard preconditioned CG therefore requires a
construction that preserves these properties.
For example, a factorized sparse approximate inverse takes
the form \cite{kolotilina1993factorized, scott2023sparse}
\begin{equation}
    M=G^{T}G,
    \qquad
    G\in\mathbb{R}^{n\times n}
    \text{ is sparse, lower triangular, and nonsingular}.
    \label{eq:factorized-spai}
\end{equation}
The factor $G$ is constructed so that $GAG^{T}$ approximates
the identity.
The representation \eqref{eq:factorized-spai} guarantees that
$M$ is symmetric positive definite, and its application requires
two sparse matrix--vector products involving $G$ and $G^{T}$,
without explicitly forming their product.

Sparsity-pattern selection largely determines the quality and
cost of a sparse approximate inverse.
A restrictive pattern may limit its effectiveness, whereas
a larger pattern increases storage and computational costs. One approach to controlling the number of nonzeros is to
first construct the approximate inverse factor $G$ on a
prescribed sparsity pattern, such as the lower triangular
part of the symbolic square or cube of
$A$~\mbox{\cite{chow2000priori,janna2015fsaipack}},
and then discard off-diagonal entries of small magnitude
through postfiltration~\mbox{\cite{kolotilina1999factorized,
bernaschi2016factored}}.
Although this approach reduces storage requirements and
application costs, the magnitude of an entry alone does
not directly measure the effect of its removal on the
quality of the preconditioner.
The choice of the dropping tolerance is often empirical
and problem dependent~\mbox{\cite{jia2013robust,
bernaschi2016factored}}.
An excessively large tolerance may eliminate entries
important for convergence, whereas an overly small
tolerance may retain many entries that contribute little
to the effectiveness of the preconditioner.

These limitations motivate adaptive methods that progressively
enlarge the sparsity pattern by selecting additional nonzero
positions according to their potential contribution to
approximation quality.
For example, SPAI selects candidate positions based on
the predicted reduction in the residual norm of each
column~\mbox{\cite{grote1997parallel,jia2017residual}}.
Adaptive FSAI uses gradient information derived from the
Kaporin number of the preconditioned matrix to enrich
the sparsity pattern of each row of
$G$~\mbox{\cite{janna2011adaptive,janna2015fsaipack,
bernaschi2019dynamic}}.
However, repeated candidate searches and local solves can
incur substantial computational costs during setup.
In many cases, setup can cost more than the subsequent
iterative solve.
To reduce the setup cost of sparse approximate inverse
preconditioners, we use a neural network to predict both
the sparsity pattern and the corresponding nonzero values
from the matrix.

\subsection{Neural construction of sparse inverse factors}
\label{subsec:neural-inverse-factors}
We seek to construct a neural operator that maps a sparse SPD
matrix $A$ to a sparse factor $G$, thereby defining an
approximate inverse preconditioner $M$.
Let $\mathcal{A}_n\subseteq\mathbb{S}_{++}^{n}$ denote the
class of matrices under consideration.
For each $A\in\mathcal{A}_n$, a candidate index set
$\Omega(A)\subseteq\{1,\ldots,n\}^{2}$ is prescribed before
network prediction.
The corresponding admissible factor space is
\begin{equation}
    \mathcal{V}_{\Omega}(A)
    =
    \left\{
        G\in\mathbb{R}^{n\times n}:
        \operatorname{supp}(G)\subseteq\Omega(A)
    \right\},
    \label{eq:candidate-factor-space}
\end{equation}
where
$\operatorname{supp}(G)=\{(i,j):G_{ij}\neq0\}$.

The objective of the neural operator is to realize the
matrix-valued mapping
\begin{equation}
    \mathcal{G}_{\theta}:
    \mathcal{A}_n\longrightarrow\mathbb{R}^{n\times n},
    \qquad
    A\longmapsto G_{\theta}(A),
    \qquad
    G_{\theta}(A)\in\mathcal{V}_{\Omega}(A),
    \label{eq:learned-factor-operator}
\end{equation}
where $\theta$ denotes the trainable parameters.
Within the candidate set, the network selects which entries to
retain and predicts their values. The resulting factor defines
the approximate inverse
\begin{equation}
    M_{\theta}(A)
    =
    G_{\theta}(A)G_{\theta}(A)^{T}
    +\varepsilon I_n
    \approx A^{-1},
    \qquad \varepsilon>0,
    \label{eq:learned-factorized-inverse}
\end{equation}
where the columns of $G_\theta(A)$ play the role of the columns
of $G^T$ in \eqref{eq:factorized-spai}. The learned factor may
be nontriangular or rank deficient. The shift ensures positive
definiteness since, for every nonzero $v\in\mathbb{R}^{n}$,
\begin{equation}
    v^{T}M_{\theta}(A)v
    =
    \left\|G_{\theta}(A)^{T}v\right\|_{2}^{2}
    +\varepsilon\|v\|_{2}^{2}
    >0.
    \label{eq:learned-inverse-positive-definiteness}
\end{equation}
Thus, $M_\theta(A)$ satisfies the structural requirements of PCG.
To apply the preconditioner to a residual $r$, we evaluate
$M_{\theta}(A)r
=G_{\theta}(A)\bigl(G_{\theta}(A)^{T}r\bigr)+\varepsilon r$
without explicitly assembling $M_{\theta}(A)$. This requires only
two sparse matrix--vector products and one vector update.

\section{Learning sparse inverse factors}

\subsection{Graph-based prediction}
\label{subsec:framework}

\begin{figure}[!htbp]
    \centering
    \includegraphics[width=\textwidth]{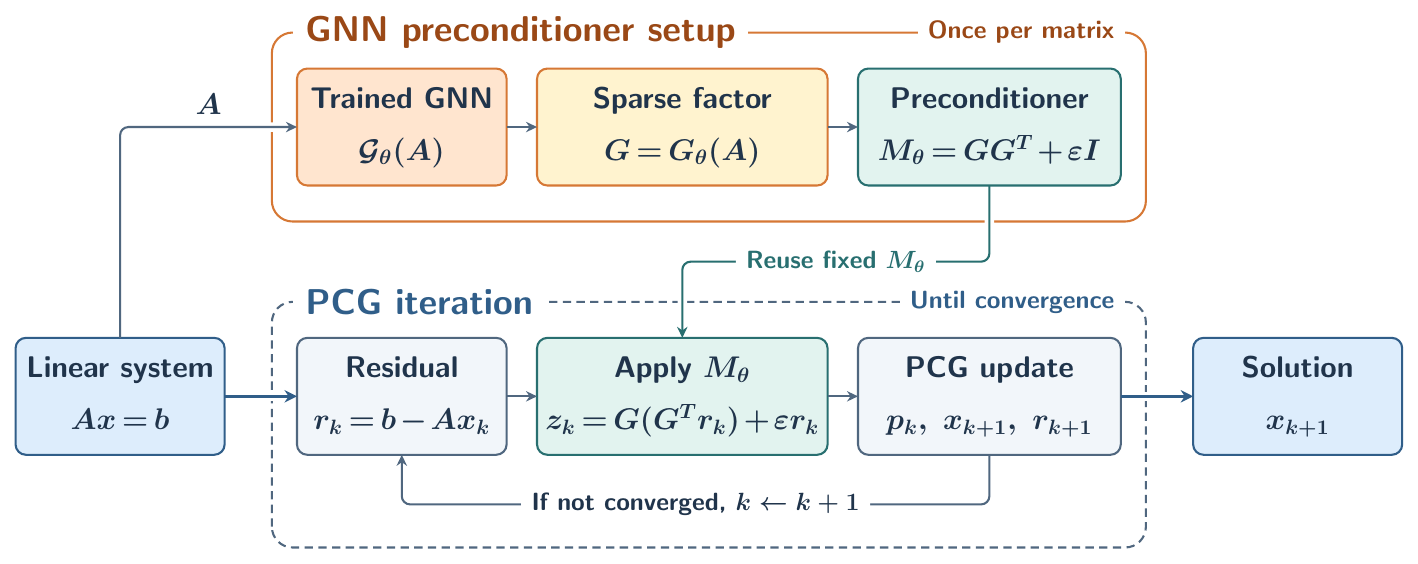}
    \caption{Preconditioner setup and PCG iteration for $Ax=b$.
    The GNN constructs $G$ once per matrix. At each iteration,
    PCG computes $z_k=G(G^T r_k)+\varepsilon r_k$ without
    explicitly forming $GG^T$.}
    \label{fig:framework}
\end{figure}

Figure~\ref{fig:framework} shows how the learned preconditioner
is used to solve $Ax=b$ by PCG.
For each matrix $A$, we evaluate the trained GNN once to obtain the sparse factor $G=G_\theta(A)$.
The preconditioner $M_\theta(A)=GG^T+\varepsilon I_n$ remains
fixed throughout the solve.

For a matrix $A\in\mathcal A_n$, we define the original matrix
graph and the candidate graph as
\begin{equation}
    \mathscr G_A=(V,E_A),\qquad
    E_A=\{(i,j):a_{ij}\neq0\},\qquad
    \mathscr G_{\Omega}=(V,\Omega(A)),
    \label{eq:two-graphs}
\end{equation}
where $V=\{1,\ldots,n\}$ and $\Omega(A)$ is the prescribed
candidate set introduced in
Section~\ref{subsec:neural-inverse-factors}.
We use $\mathscr G$ for graphs and $\mathcal G_{\theta}$ for
the learned matrix-to-factor operator.
The candidate set is constructed from the input matrix before
network evaluation and contains all diagonal positions.
Its specific construction is described in the following
subsection.

\begin{figure}[!htbp]
    \centering
    \includegraphics[width=\textwidth]{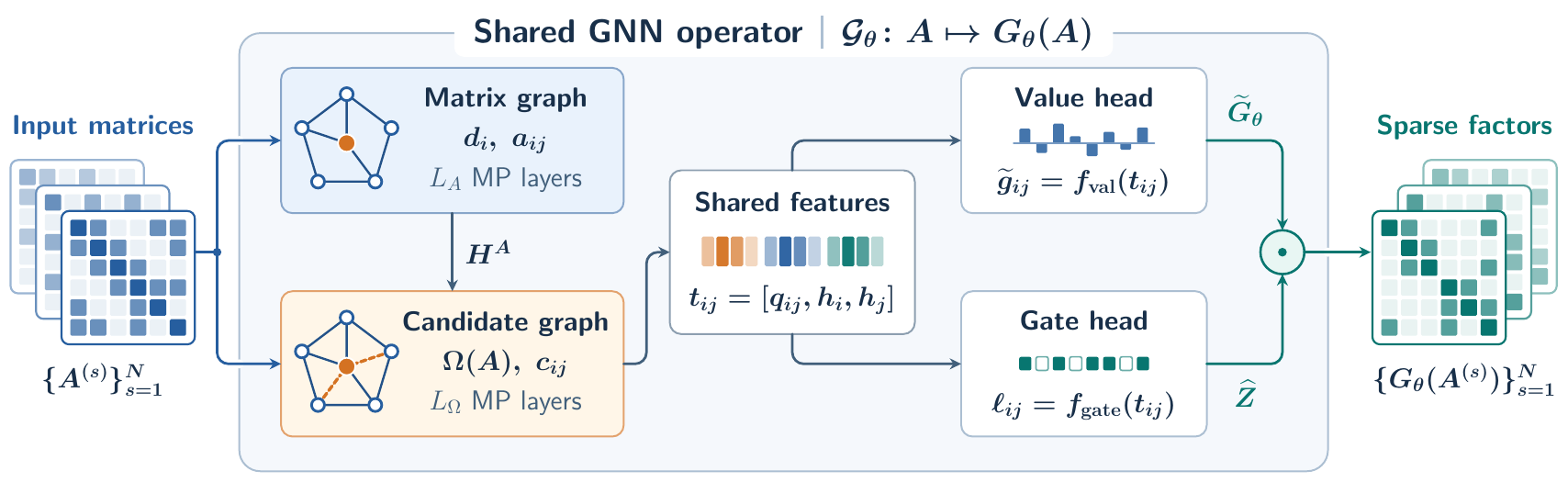}
    \caption{The stacks represent a family of matrices and their
    predicted factors. The same operator $\mathcal G_\theta$ maps
    each $A^{(s)}$ independently to $G_\theta(A^{(s)})$. For a single
    matrix $A$, the GNN uses message passing (MP) on two graphs.
    The value head predicts coefficients, and thresholding the gate
    probabilities gives the mask $\widehat Z$. At inference,
    $G_\theta(A)=\widetilde G_\theta(A)\odot\widehat Z$.}
    \label{fig:gnn}
\end{figure}

Figure~\ref{fig:gnn} illustrates the matrix-to-factor operator
$\mathcal G_\theta\colon A\mapsto G_\theta(A)$ introduced in
Section~\ref{subsec:neural-inverse-factors}. We learn one set of
parameters $\theta$ from a family of matrices. For a new matrix
$A$, the same GNN first encodes its nonzero couplings and then
propagates the node representations over the candidate graph
to predict a sparse factor specific to $A$.

The node descriptors $d_i$ contain the available node attributes.
Using these descriptors and the matrix entries $a_{ij}$, we
initialize the node and edge representations, respectively, and
apply $L_A$ message-passing layers according to
\begin{equation}
    h_i^0=\phi_v(d_i),\qquad
    e_{ij}^0=\phi_e(a_{ij}),\qquad
    H^A=\operatorname{MP}_A^{(L_A)}(H^0,E^0;E_A),
    \label{eq:matrix-graph-encoding}
\end{equation}
where $H^0=(h_i^0)_i$,
$E^0=(e_{ij}^0)_{(i,j)\in E_A}$,
and $H^A=(h_i^A)_i$ collects the resulting node representations.
Here, $\phi_v$ and $\phi_e$ are trainable node and edge encoders,
and $\operatorname{MP}_A^{(L_A)}$ denotes a stack of $L_A$
message-passing layers on the original graph \cite{gilmer2017neural}.
The parameters of all encoders, message-passing layers, and
prediction heads are collected in $\theta$.

We then propagate information over the candidate graph, which may
include factor positions corresponding to zero entries of $A$. For
each $(i,j)\in\Omega(A)$, we form the initial edge representation by
combining the encoded endpoints with the candidate descriptor
$c_{ij}$, which measures normalized column correlation.
Specifically, we set
\begin{equation}
    \begin{aligned}
        q_{ij}^0
        &=\phi_{\Omega}(c_{ij},h_i^A,h_j^A),\\
        (H,Q)
        &=\operatorname{MP}_{\Omega}^{(L_{\Omega})}
        (H^A,Q^0;\Omega(A)),
    \end{aligned}
    \label{eq:candidate-graph-encoding}
\end{equation}
where $Q^0=(q_{ij}^0)_{(i,j)\in\Omega(A)}$.
The map $\phi_{\Omega}$ is a trainable candidate-edge encoder,
and $\operatorname{MP}_{\Omega}^{(L_{\Omega})}$ comprises
$L_{\Omega}$ message-passing layers on the candidate graph.
The outputs $H=(h_i)_i$ and
$Q=(q_{ij})_{(i,j)\in\Omega(A)}$ collect the final node and
candidate-edge representations, respectively.
These layers update both representations, providing context
for the numerical and structural predictions.

The final representation of each candidate position is decoded
by a value head and a gate head:
\begin{equation}
    \begin{aligned}
        t_{ij}&=[q_{ij},h_i,h_j],\\
        \widetilde g_{ij}
        &=f_{\mathrm{val}}(t_{ij}),\qquad
        \ell_{ij}=f_{\mathrm{gate}}(t_{ij}),
        \quad (i,j)\in\Omega(A).
    \end{aligned}
    \label{eq:dual-head-prediction}
\end{equation}
Here, brackets denote concatenation, and $f_{\mathrm{val}}$ and
$f_{\mathrm{gate}}$ are trainable scalar-valued prediction heads.
At each candidate position, the value head predicts the factor
coefficient $\widetilde g_{ij}$, and the gate head predicts the
real-valued parameter $\ell_{ij}$ that determines the activation
probability.
The ungated factor is assembled as
\begin{equation}
    [\widetilde G_{\theta}(A)]_{ij}
    =
    \begin{cases}
        \widetilde g_{ij}, &(i,j)\in\Omega(A),\\
        0, &(i,j)\notin\Omega(A).
    \end{cases}
    \label{eq:ungated-factor}
\end{equation}
During training, we use the gated factor
\begin{equation}
    G_{\theta}(A;Z)
    =
    \widetilde G_{\theta}(A)\odot Z,
    \qquad Z_{ii}=1,
    \label{eq:training-gated-factor}
\end{equation}
where $Z$ is the gate mask with entries in $[0,1]$ on the
candidate positions and $\odot$ denotes entrywise multiplication.
The off-diagonal gates are generated from $\ell_{ij}$ using
a reparameterized stochastic relaxation.
The two heads share the graph representations and are trained
jointly through the gated factor.
The preconditioner-quality objective supplies gradients to both
the predicted coefficients and the gates, while the sparsity
constraint controls gate activation.
Consequently, the retained positions and their coefficients
are optimized together.
The gate parameterization and training objectives are specified
in the subsequent subsections.

At inference, the stochastic gates are replaced by deterministic
binary decisions based on their activation probabilities.
The diagonal gates remain equal to one, and entries rejected
by the remaining gates are removed from sparse storage.
Denoting the resulting binary mask by $\widehat Z$, we obtain
\begin{equation}
    \begin{aligned}
        G_{\theta}(A)
        &=\widetilde G_{\theta}(A)\odot\widehat Z,\\
        M_{\theta}(A)
        &=G_{\theta}(A)G_{\theta}(A)^T+\varepsilon I_n.
    \end{aligned}
    \label{eq:pruned-preconditioner}
\end{equation}
The network is evaluated only during setup. Each PCG iteration
then applies the stored factor as shown in Figure~\ref{fig:framework}.

\subsection{Candidate-space construction and edge features}
\label{subsec:candidate-space}

Following classical a priori sparsity-pattern construction
for sparse approximate inverses \cite{chow2000priori}, we use symbolic matrix
powers to introduce admissible positions beyond the
original sparsity pattern.
The resulting candidate set $\Omega(A)$ specifies the admissible
support of $G_{\theta}(A)$. Within this set, the network jointly
predicts the entries to retain and their values.

Let $B$ denote the binary adjacency matrix of the original
matrix graph, including all diagonal positions:
\begin{equation}
    B_{ij}
    =
    \begin{cases}
        1, & i=j \text{ or } a_{ij}\neq0,\\
        0, & \text{otherwise}.
    \end{cases}
    \label{eq:original-symbolic-adjacency}
\end{equation}
The two-hop candidate set is defined by
\begin{equation}
    \Omega_2(A)
    =
    \operatorname{supp}(B^2).
    \label{eq:two-hop-candidate-set}
\end{equation}
Since $B$ contains all self-loops, this set includes
the original matrix pattern and additional positions
connected through a common neighbor.
The product is evaluated symbolically, so a position
is included whenever a corresponding path exists,
irrespective of numerical cancellation in $A^2$.

To extend the reach to three hops while moderating
candidate growth, we first filter the original
off-diagonal edges by magnitude.
Define the unordered edge set and its associated strengths as
\begin{equation}
    \mathcal P(A)
    =
    \left\{
        (i,j):1\leq i<j\leq n,\ a_{ij}\neq0
    \right\},
    \qquad
    s_{ij}=|a_{ij}|.
    \label{eq:original-edge-strength}
\end{equation}
For a prescribed fraction $\rho\in[0,1]$, we globally retain
the $\lceil\rho|\mathcal P(A)|\rceil$ strongest pairs,
with ties resolved by a fixed lexicographic ordering.
Both orientations of each selected pair and all diagonal
positions are retained.
Let $B_\rho$ denote the resulting symmetric binary
adjacency matrix.
The filtered three-hop candidate set is
\begin{equation}
    \Omega_{3,\rho}(A)
    =
    \operatorname{supp}(B_\rho^3)
    =
    \left\{
        (i,j):d_\rho(i,j)\leq3
    \right\},
    \label{eq:filtered-three-hop-candidates}
\end{equation}
where $d_\rho$ is the shortest-path distance in the
filtered graph.
Thus, candidate construction first selects original
couplings and then expands their symbolic reachability.
Filtering affects only the candidate graph. The encoder still
uses the full matrix graph. Since filtering can remove an edge
without leaving a path of length at most three between its
endpoints, $\Omega_{3,\rho}(A)$ need not contain $\Omega_2(A)$.
The final factor pattern is selected by the learned gates
within the prescribed candidate set.

For the numerical description of candidate positions,
we draw inspiration from sparsity-pattern selection
in classical adaptive SPAI \cite{grote1997parallel}.
For a current approximate inverse column $m_k$, let
$r_k=e_k-Am_k$.
These methods assess a new index $j$ through a scalar
correction while holding the existing coefficients fixed:
\begin{equation}
    \begin{aligned}
        \alpha_{jk}^{*}
        &=
        \operatorname*{arg\,min}_{\alpha\in\mathbb R}
        \|r_k-\alpha Ae_j\|_2^2
        =
        \frac{(Ae_j)^Tr_k}{\|Ae_j\|_2^2},
        \\
        \Delta_{jk}
        &=
        \|r_k\|_2^2
        -
        \|r_k-\alpha_{jk}^{*}Ae_j\|_2^2
        =
        \frac{\bigl((Ae_j)^Tr_k\bigr)^2}
             {\|Ae_j\|_2^2}.
    \end{aligned}
    \label{eq:spai-pattern-selection-indicator}
\end{equation}
These methods give preference to indices with larger predicted
residual reductions $\Delta_{jk}$ when augmenting the pattern and
then solve the least-squares problem again.
Since $r_k$ depends on the matrix columns involved in
the current approximation, this criterion incorporates
column inner products.

This dependence motivates a column-correlation feature normalized
by the regularized squared norm of column $j$. For each candidate
position $(i,j)$, we define
\begin{equation}
    c_{ij}
    =
    \frac{(Ae_i)^T(Ae_j)}
         {\|Ae_j\|_2^2+\eta},
    \qquad
    (i,j)\in\Omega(A),
    \qquad \eta>0,
    \label{eq:candidate-column-correlation}
\end{equation}
where $\eta>0$ stabilizes the denominator. For symmetric $A$,
the numerator is $(A^2)_{ij}$. Thus, a candidate at distance
three in the original graph has $c_{ij}=0$. For these positions, the candidate encoder in
\eqref{eq:candidate-graph-encoding} can still use the endpoint
representations to distinguish different pairs.

\subsection{Learned pruning of sparse inverse factors}
\label{subsec:learned-pruning}

\begingroup
\emergencystretch=2em
LearningFSAI and adaptive FSAI share the common goal of
identifying important couplings that improve preconditioning
quality while maintaining the sparsity of the inverse factor.
Starting from an initial sparse pattern, adaptive FSAI
progressively adds entries to each row using a gradient
criterion derived from the Kaporin number of the
preconditioned matrix~\mbox{\cite{janna2011adaptive,
janna2015fsaipack,bernaschi2019dynamic}}.
Successive pattern expansions allow the search to reach
vertices several hops away in the matrix graph.
LearningFSAI approaches the same pattern selection problem
through learned pruning.
We first construct a multihop candidate set $\Omega(A)$
and then learn which entries to retain and what coefficients
to assign to them.
By evaluating the residual and energy-error losses on the
preconditioner constructed from the gated factor, we allow
approximation quality to guide both pattern selection and
coefficient prediction, while controlling the expected
fraction of retained~entries.

The candidate set $\Omega(A)$ specifies admissible factor
positions, while the gate head determines which positions
are retained.
For each off-diagonal candidate $(i,j)$, we associate the
predicted coefficient $\widetilde g_{ij}$ with a
Hard-Concrete gate $Z_{ij}\in[0,1]$, parameterized by the
gate-head output $\ell_{ij}$.
During training, the factor has entries
\begin{equation}
    [G_{\theta}(A;Z)]_{ij}
    =
    \widetilde g_{ij}Z_{ij},
    \qquad (i,j)\in\Omega(A),
    \qquad Z_{ii}=1,
    \label{eq:entrywise-gated-factor}
\end{equation}
and is zero outside $\Omega(A)$.
The diagonal gates are fixed, so pruning acts only on
off-diagonal candidate positions.

For a fixed temperature $\beta>0$, an off-diagonal gate
is sampled through
\begin{equation}
    \begin{aligned}
        U_{ij}
        &\sim\operatorname{Uniform}(0,1),\\
        S_{ij}
        &=
        \sigma\!\left(
            \frac{\log U_{ij}-\log(1-U_{ij})+\ell_{ij}}
                 {\beta}
        \right),\\
        \overline S_{ij}
        &=
        \gamma+(\zeta-\gamma)S_{ij},\\
        Z_{ij}
        &=
        \min\{1,\max\{0,\overline S_{ij}\}\},
    \end{aligned}
    \label{eq:hard-concrete-sampling}
\end{equation}
where $\sigma(t)=(1+e^{-t})^{-1}$ and
$\gamma<0<1<\zeta$.
We first stretch the binary Concrete variable
$S_{ij}$~\cite{maddison2017the} to $(\gamma,\zeta)$ and then clip it
to $[0,1]$. This transformation introduces point masses at zero and
one while retaining a continuous component on $(0,1)$. The
underlying continuous distribution allows efficient gradient-based
optimization of the Hard-Concrete gates while permitting exact zeros
in the factor. The gate parameters and factor coefficients can thus
be trained jointly.

The probability that an off-diagonal gate is active
has the closed-form expression \cite{louizos2018learning}
\begin{equation}
    p_{ij}
    :=
    \Pr(Z_{ij}>0)
    =
    \sigma\!\left(
        \ell_{ij}
        -
        \beta\log\frac{-\gamma}{\zeta}
    \right),
    \qquad
    \Pr(Z_{ij}=0)=1-p_{ij}.
    \label{eq:hard-concrete-activation-probability}
\end{equation}
Increasing $\ell_{ij}$ increases the activation probability.
Here, $p_{ij}$ describes the probability of a nonzero gate
and is distinct from the mean gate value
$\mathbb E[Z_{ij}]$.

At inference, stochastic sampling is replaced by a
deterministic decision based on the activation probability:
\begin{equation}
    \widehat Z_{ij}
    =
    \begin{cases}
        1, & i=j,\\
        \mathbf{1}\{p_{ij}\geq\tau\},
        & i\neq j,\ (i,j)\in\Omega(A),
    \end{cases}
    \qquad \tau\in(0,1),
    \label{eq:hard-concrete-inference-mask}
\end{equation}
where $\tau$ is a prescribed retention threshold.
The resulting factor is
\begin{equation}
    G_{\theta}(A)
    =
    \widetilde G_{\theta}(A)\odot\widehat Z,
    \label{eq:hard-concrete-pruned-factor}
\end{equation}
where retained entries keep their predicted coefficients
and rejected entries are removed from sparse storage.

\section{Loss design}
\label{sec:energy-pruning-stability}

We train the network by minimizing an objective that combines
a residual loss, an energy loss, and a penalty on the expected
retention ratio.
For a training batch $\{A^{(s)}\}_{s=1}^{N}$, the complete
objective is
\begin{equation}
    \begin{aligned}
        \mathcal L(\theta)
        &=
        \frac{1}{N}\sum_{s=1}^{N}
        \mathbb E_{Z,r}
        \left[
            \ell_{\mathrm{res}}
            \bigl(M_\theta(A^{(s)};Z);r\bigr)
        \right]
        \\
        &\quad+
        \frac{\alpha_E}{N}\sum_{s=1}^{N}
        \mathbb E_{Z,x}
        \left[
            \ell_E
            \bigl(M_\theta(A^{(s)};Z);x\bigr)
        \right]
        \\
        &\quad+
        \lambda_0\overline q_\theta
        +
        \frac{\mu}{2}
        \bigl(\overline q_\theta-q_\star\bigr)^2,
    \end{aligned}
    \label{eq:training-objective}
\end{equation}
where
\begin{equation}
    M_\theta(A;Z)
    =
    G_\theta(A;Z)G_\theta(A;Z)^T+\varepsilon I_n,
    \qquad \varepsilon>0.
    \label{eq:gated-preconditioner}
\end{equation}
Here, $\alpha_E\geq0$ weights the energy term,
$\lambda_0\geq0$ controls the linear sparsity penalty,
$\mu>0$ penalizes deviations from the target retention
ratio $q_\star\in(0,1)$, and $\overline q_\theta$
is the batch-averaged expected off-diagonal retention
ratio.
The expectations are taken over the stochastic gates
and nonzero probe vectors and are approximated by sampling.
The three components are described below.

\subsection{Residual term}
\label{subsec:residual-loss}

For a nonzero residual probe $r\in\mathbb R^n$, define
\begin{equation}
    \ell_{\mathrm{res}}(M;r)
    =
    \frac{\|(AM-I_n)r\|_2^2}{\|r\|_2^2}.
    \label{eq:residual-loss}
\end{equation}
If the current residual is $r$, applying the correction $Mr$ gives a
new residual $r-AMr$. The loss in \eqref{eq:residual-loss}
measures the squared relative residual after this correction.
Minimizing it therefore
encourages $M$ to approximate the action of $A^{-1}$ on the sampled
residual directions.

The residual term is also connected to the Frobenius-norm
objective used in classical sparse approximate inverse
methods.
For fixed $A$ and $M$, let $\widehat r$ be uniformly
distributed on the Euclidean unit sphere \cite{avron2011randomized}.
Then
\begin{equation}
    \mathbb E
    \left[
        \ell_{\mathrm{res}}(M;\widehat r)
    \right]
    =
    \frac{1}{n}\|AM-I_n\|_F^2.
    \label{eq:residual-frobenius}
\end{equation}
To see this, set $K=AM-I_n$ and use
$\mathbb E[\widehat r\widehat r^T]=I_n/n$:
\begin{equation}
    \begin{aligned}
        \mathbb E[\|K\widehat r\|_2^2]
        &=
        \operatorname{tr}
        \left(
            K^TK\,
            \mathbb E[\widehat r\widehat r^T]
        \right)
        \\
        &=
        \frac{1}{n}\operatorname{tr}(K^TK)
        =
        \frac{1}{n}\|K\|_F^2.
    \end{aligned}
    \label{eq:residual-trace-identity}
\end{equation}
The derivation of \eqref{eq:residual-frobenius} uses only the
second-moment identity $\mathbb E[\widehat r\widehat r^T]=I_n/n$
for the normalized probe $\widehat r=r/\|r\|_2$. More generally,
the probe distribution determines how the residual loss weights
errors in different directions.

\subsection{Energy term}
\label{subsec:energy-loss}

The residual term measures the squared relative residual in the
Euclidean norm after a correction. For ill-conditioned systems,
a small relative residual can coexist with a large relative error
in the solution.
To compare the two measures for the same correction, let $x$ be
a nonzero solution probe, set $b=Ax$, and write $e=x-Mb$.
Since $b-AMb=Ae$, the squared relative residual and the squared
relative energy error satisfy
\begin{equation}
    \frac{\|b-AMb\|_2^2}{\|b\|_2^2}
    =
    \frac{e^TA^2e}{x^TA^2x},
    \qquad
    \frac{\|e\|_A^2}{\|x\|_A^2}
    =
    \frac{e^TAe}{x^TAx}.
    \label{eq:residual-energy-comparison}
\end{equation}
In the eigenbasis of $A$, the first numerator in
\eqref{eq:residual-energy-comparison} weights each squared error
component by the square of the corresponding eigenvalue, whereas
the second weights it by the eigenvalue itself. Thus, components
associated with small eigenvalues can account for a substantial
share of the energy error but only a small share of the residual.

PCG minimizes the $A$-norm of the error over successive affine
Krylov subspaces \cite{saad2003iterative}. To assess the accuracy
of the correction $Mb$ in this same norm, we define the energy loss
for $x\ne 0$ by
\begin{equation}
    \ell_E(M;x)
    =
    \frac{\|(MA-I_n)x\|_A^2}{\|x\|_A^2},
    \qquad
    \|v\|_A=(v^TAv)^{1/2}.
    \label{eq:energy-loss}
\end{equation}
To relate this term to preconditioned convergence, introduce
the symmetric positive definite operator
\begin{equation}
    \mathcal B=A^{1/2}MA^{1/2}.
    \label{eq:symmetric-preconditioned-operator}
\end{equation}
Since
\begin{equation}
    MA=A^{-1/2}\mathcal B A^{1/2},
    \label{eq:similarity}
\end{equation}
$MA$ and $\mathcal B$ have the same positive eigenvalues.
The symmetric operator in \eqref{eq:symmetric-preconditioning}
has this spectrum as well. Indeed, for $X=A^{1/2}M^{1/2}$,
the two symmetric operators are $X^TX$ and $XX^T$, and $X$
is nonsingular.

\begin{proposition}[Energy loss and spectral quality]
\label{prop:loss-to-effectiveness}
Let $A$ and $M$ be SPD, and let
$\{(\lambda_i,v_i)\}_{i=1}^{n}$ be an orthonormal
eigensystem of $\mathcal B=A^{1/2}MA^{1/2}$.
For any $x\ne 0$, write $y=A^{1/2}x=\sum_{i=1}^{n}c_iv_i$. Then
\begin{equation}
    \ell_E(M;x)
    =
    \frac{y^T(\mathcal B-I_n)^2y}{y^Ty}
    =
    \frac{
        \sum_{i=1}^{n}(\lambda_i-1)^2|c_i|^2
    }{
        \sum_{i=1}^{n}|c_i|^2
    }.
    \label{eq:energy-spectral-form}
\end{equation}
If $\widehat y$ is uniformly distributed on the
Euclidean unit sphere, then
\begin{equation}
    \mathbb E
    \left[
        \ell_E(M;A^{-1/2}\widehat y)
    \right]
    =
    \frac{1}{n}\|\mathcal B-I_n\|_F^2.
    \label{eq:energy-frobenius}
\end{equation}
Moreover, with
$\delta=\|\mathcal B-I_n\|_2$,
\begin{equation}
    \sup_{x\neq0}\ell_E(M;x)=\delta^2.
    \label{eq:energy-worst-case}
\end{equation}
If $\delta<1$, then
\begin{equation}
    \lambda_i\in[1-\delta,1+\delta],
    \qquad
    \kappa(\mathcal B)
    \leq
    \frac{1+\delta}{1-\delta}.
    \label{eq:condition-from-energy}
\end{equation}
\end{proposition}

\begin{proof}
Using $y=A^{1/2}x$, we obtain
\begin{equation}
    A^{1/2}(MA-I_n)x=(\mathcal B-I_n)y,
    \qquad
    \|x\|_A^2=\|y\|_2^2.
    \label{eq:energy-coordinate-transform}
\end{equation}
These identities give the first equality in
\eqref{eq:energy-spectral-form}. Expanding in the orthonormal
eigenbasis gives the second.
The identity \eqref{eq:energy-frobenius} follows from
$\mathbb E[\widehat y\widehat y^T]=I_n/n$ and the
trace argument used in
\eqref{eq:residual-trace-identity}.
Taking the supremum over nonzero $y$ yields
\eqref{eq:energy-worst-case}.
Finally, symmetry implies
$|\lambda_i-1|\leq\|\mathcal B-I_n\|_2=\delta$,
which gives \eqref{eq:condition-from-energy}.
\end{proof}

\begin{corollary}[Relation between the isotropic losses]
\label{cor:isotropic-losses}
For fixed SPD matrices $A$ and $M$, let $L_{\rm res}^{\rm iso}$
and $L_E^{\rm iso}$ denote the expectations in
\eqref{eq:residual-frobenius} and \eqref{eq:energy-frobenius},
respectively. In the first expectation, the normalized residual
probe is uniformly distributed on the Euclidean unit sphere.
In the second, the normalized energy coordinate
$A^{1/2}x/\|x\|_A$ is uniformly distributed on the same sphere. Then
\begin{equation}
    L_{\rm res}^{\rm iso}
    =L_E^{\rm iso}+\frac{1}{2n}\|AM-MA\|_F^2.
    \label{eq:isotropic-loss-relation}
\end{equation}
\end{corollary}

\begin{proof}
Expanding the squared norms and using cyclic invariance of the trace gives
\[
    \|AM-I_n\|_F^2-\|\mathcal B-I_n\|_F^2
    =\operatorname{tr}(A^2M^2)-\operatorname{tr}(AMAM)
    =\tfrac12\|AM-MA\|_F^2.
\]
Dividing by $n$ and applying the two expectation identities gives
\eqref{eq:isotropic-loss-relation}.
\end{proof}

The isotropic residual loss measures the mean squared deviation of
the eigenvalues from one and penalizes noncommutativity of $A$ and
$M$. Adding $\alpha_E L_E^{\rm iso}$ increases the coefficient of
the spectral term from $1$ to $1+\alpha_E$ and leaves the
coefficient of the commutator term unchanged. Under these isotropy
assumptions, $\alpha_E$ thus controls the weight of the spectral
term relative to the commutator penalty. More generally, we can choose the distribution of the
solution probes independently of the residual probe distribution.
This allows us to emphasize selected error components while
retaining the classical inverse-residual objective
\eqref{eq:residual-frobenius}.

The condition number in
\eqref{eq:condition-from-energy} governs the standard
CG convergence bound \cite{saad2003iterative}.
Let $e_k=x_\star-x_k$ denote the error after $k$ PCG iterations
for $Ax=b$, where $x_\star=A^{-1}b$ and $e_0\ne0$.
The error in \eqref{eq:symmetric-preconditioning} is $M^{-1/2}e_k$,
whose norm in the transformed system equals $\|e_k\|_A$.
The standard estimate therefore gives, in exact arithmetic,
\begin{equation}
    \frac{\|e_k\|_A}
         {\|e_0\|_A}
    \leq
    2\left(
        \frac{\sqrt{\kappa(\mathcal B)}-1}
             {\sqrt{\kappa(\mathcal B)}+1}
    \right)^k.
    \label{eq:cg-estimate}
\end{equation}
The estimate \eqref{eq:condition-from-energy} controls the
condition number when the spectrum lies close to unity.
The energy loss also measures the overall scale of the approximate inverse. For example,
if $M=cA^{-1}$ with $c>0$, then $\ell_E(M;x)=(c-1)^2$ for every
nonzero $x$, whereas $\kappa(\mathcal B)=1$ and PCG converges in
at most one iteration in exact arithmetic.
To isolate the effect of spectral spread, let
$a=\lambda_{\min}(\mathcal B)$ and $b=\lambda_{\max}(\mathcal B)$.
For $s>0$, $\|s\mathcal B-I_n\|_2=\max\{|sa-1|,|sb-1|\}$.
The minimum occurs at $s=2/(a+b)$, where the two endpoint
deviations have equal magnitude. Hence
\begin{equation}
    \min_{s>0}\|s\mathcal B-I_n\|_2
    =\frac{b-a}{b+a}
    =\frac{\kappa(\mathcal B)-1}{\kappa(\mathcal B)+1}.
    \label{eq:scale-invariant-spectral-error}
\end{equation}
The energy loss targets eigenvalues near one because it measures
how closely $M(Ax)$ approximates $x$ in the $A$-norm.

The locality of the candidate space in
Section~\ref{subsec:candidate-space} motivates our choice of
solution probes. For elliptic problems, the exact inverse generally
couples distant nodes. In contrast, if every nonzero entry of $G$
connects nodes at most $p$ hops apart in the graph of $A$, then
each nonzero entry of $GG^T$ connects nodes at most $2p$ hops
apart. Indeed, $(GG^T)_{ij}\ne 0$ requires a column index $k$
for which both $G_{ik}$ and $G_{jk}$ are nonzero. This limited
range can make it difficult to recover algebraically smooth
components that extend over many graph neighborhoods.

An isotropic random solution probe can give these components
little weight. If $\mathbb E[zz^T]=I_n$, then the energy coordinate
$y=A^{1/2}z$ satisfies $\mathbb E[yy^T]=A$. Before normalization,
the expected energy along each unit eigenvector of $A$ therefore
equals the corresponding eigenvalue. Modes associated with small
eigenvalues may consequently account for only a small fraction of
the initial probe energy.

To increase the relative contribution of algebraically smooth
components, we apply weighted Jacobi relaxation to the homogeneous
system $Ax=0$. With suitable damping, this relaxation attenuates
oscillatory components more strongly than algebraically smooth
ones \cite{xu2017algebraic}. Each step requires one sparse
matrix--vector product, diagonal scaling, and a vector update,
so the probes can be generated in parallel at low cost.
Starting from $z$, we obtain the solution probe
\begin{equation}
    x=
    (I_n-\omega_JD^{-1}A)^{k_J}z,
    \qquad
    D=\operatorname{diag}(A),
    \label{eq:jacobi-filtered-probe}
\end{equation}
where $z$ is a random starting vector,
$\omega_J>0$ is the Jacobi parameter, and
$k_J\in\mathbb N_0$ is the number of filtering steps.

Let $\{w_i\}_{i=1}^n$ be a $D$-orthonormal eigenbasis satisfying
$Aw_i=\mu_iDw_i$. Each Jacobi step scales $w_i$ by
$1-\omega_J\mu_i$. Substituting $z=\sum_{i=1}^n a_iw_i$ into
\eqref{eq:jacobi-filtered-probe} gives
\begin{equation}
    \|x\|_A^2
    = \sum_{i=1}^n \mu_i
      |1-\omega_J\mu_i|^{2k_J}|a_i|^2.
    \label{eq:jacobi-probe-energy}
\end{equation}
For example, if $0<\omega_J\leq 1/\max_i\mu_i$ and $k_J\geq1$,
the attenuation factor $|1-\omega_J\mu_i|^{k_J}$ decreases with
$\mu_i$. The filter then preserves a larger fraction of the initial
amplitude of modes with small $\mu_i$. Each mode's contribution to
the filtered energy also depends on its initial energy $\mu_i|a_i|^2$.

To evaluate \eqref{eq:energy-spectral-form} on a filtered probe,
we require $x\ne 0$. We then define
\begin{equation}
    \widetilde y
    =
    \frac{A^{1/2}x}{\|x\|_A},
    \qquad
    C_J
    =
    \mathbb E[\widetilde y\widetilde y^T].
    \label{eq:filtered-probe-covariance}
\end{equation}
Then
\begin{equation}
    \mathbb E[\ell_E(M;x)]
    =
    \operatorname{tr}
    \left(
        (\mathcal B-I_n)^2C_J
    \right),
    \qquad
    \operatorname{tr}(C_J)=1.
    \label{eq:covariance-weighted-energy}
\end{equation}
For fixed $A$ and $M$, expanding this trace in the orthonormal
eigenbasis $\{v_i\}$ of $\mathcal B$ gives
\begin{equation}
    \mathbb E_x[\ell_E(M;x)]=\sum_{i=1}^n\pi_i(\lambda_i-1)^2,
    \qquad
    \pi_i=v_i^TC_Jv_i
         =\mathbb E_x[|v_i^T\widetilde y|^2].
    \label{eq:filtered-spectral-weights}
\end{equation}
The weights are nonnegative and sum to one. Jacobi smoothing
attenuates the generalized eigenmodes of $(A,D)$ as described in
\eqref{eq:jacobi-probe-energy}. In the eigenbasis of $\mathcal B$,
the weight $\pi_i$ is the mean squared projection of the normalized
energy probe onto $v_i$. Thus, if $\pi_i$ is sufficiently small, even a large deviation
$|\lambda_i-1|$ contributes little to the mean loss.

We leave the isotropic residual probes unfiltered to preserve
the Frobenius-norm identity \eqref{eq:residual-frobenius}.
The residual term thus measures the overall quality of the inverse
approximation, while the energy term gives additional weight to
directions with larger mean squared projections of the normalized
energy probes in \eqref{eq:filtered-spectral-weights}. We use Jacobi
filtering only during training, so it adds no work when applying
the learned preconditioner.

\subsection{Retention-ratio control}
\label{subsec:retention-ratio-control}

To control the factor sparsity, we use the activation
probabilities of the off-diagonal Hard-Concrete gates.
Let
\begin{equation}
    \Omega_{\mathrm{off}}(A)
    =
    \{(i,j)\in\Omega(A):i\neq j\}.
    \label{eq:offdiagonal-candidate-set}
\end{equation}
For a nonempty off-diagonal candidate set, define
\begin{equation}
    \begin{aligned}
        q_\theta(A)
        &=
        \frac{1}{|\Omega_{\mathrm{off}}(A)|}
        \sum_{(i,j)\in\Omega_{\mathrm{off}}(A)}
        p_{ij},
        \\
        \overline q_\theta
        &=
        \frac{1}{N}\sum_{s=1}^{N}
        q_\theta(A^{(s)}).
    \end{aligned}
    \label{eq:expected-retention-ratio}
\end{equation}
By linearity of expectation, $q_\theta(A)$ is the
expected fraction of active off-diagonal candidate
positions.
The diagonal positions are excluded because their
gates are fixed at one.
Averaging the normalized ratios across matrices gives each training
matrix equal weight regardless of the size of its candidate set.

The retention-ratio control term is
\begin{equation}
    \mathcal L_{\mathrm{keep}}(\theta)
    =
    \lambda_0\overline q_\theta
    +
    \frac{\mu}{2}
    \bigl(\overline q_\theta-q_\star\bigr)^2.
    \label{eq:retention-control-loss}
\end{equation}
The linear term promotes sparsity. The quadratic term penalizes
deviations above and below the target retention ratio, discouraging
both excessive retention and excessive pruning. Since $p_{ij}$ is
differentiable with respect to $\ell_{ij}$, we can optimize this
term jointly with the residual and energy terms.
The sparsity penalty thus acts on the batch-averaged expected
off-diagonal retention ratio during training.

\section{Numerical experiments}
\label{sec:numerical-experiments}

\subsection{Test problems and datasets}
\label{subsec:test-problems-datasets}

We consider four classes of elliptic problems. The first is
three-dimensional multiscale diffusion with reservoir permeability
fields. The second is the pressure Poisson problem arising in a
projection method for channel flow past an obstacle. The remaining
two are anisotropic and heterogeneous diffusion on two-dimensional
star-shaped domains. Figure~\ref{fig:test-problems} shows
representative coefficient fields and domains.

\begin{figure}[htbp]
    \centering
    \includegraphics[width=\textwidth]{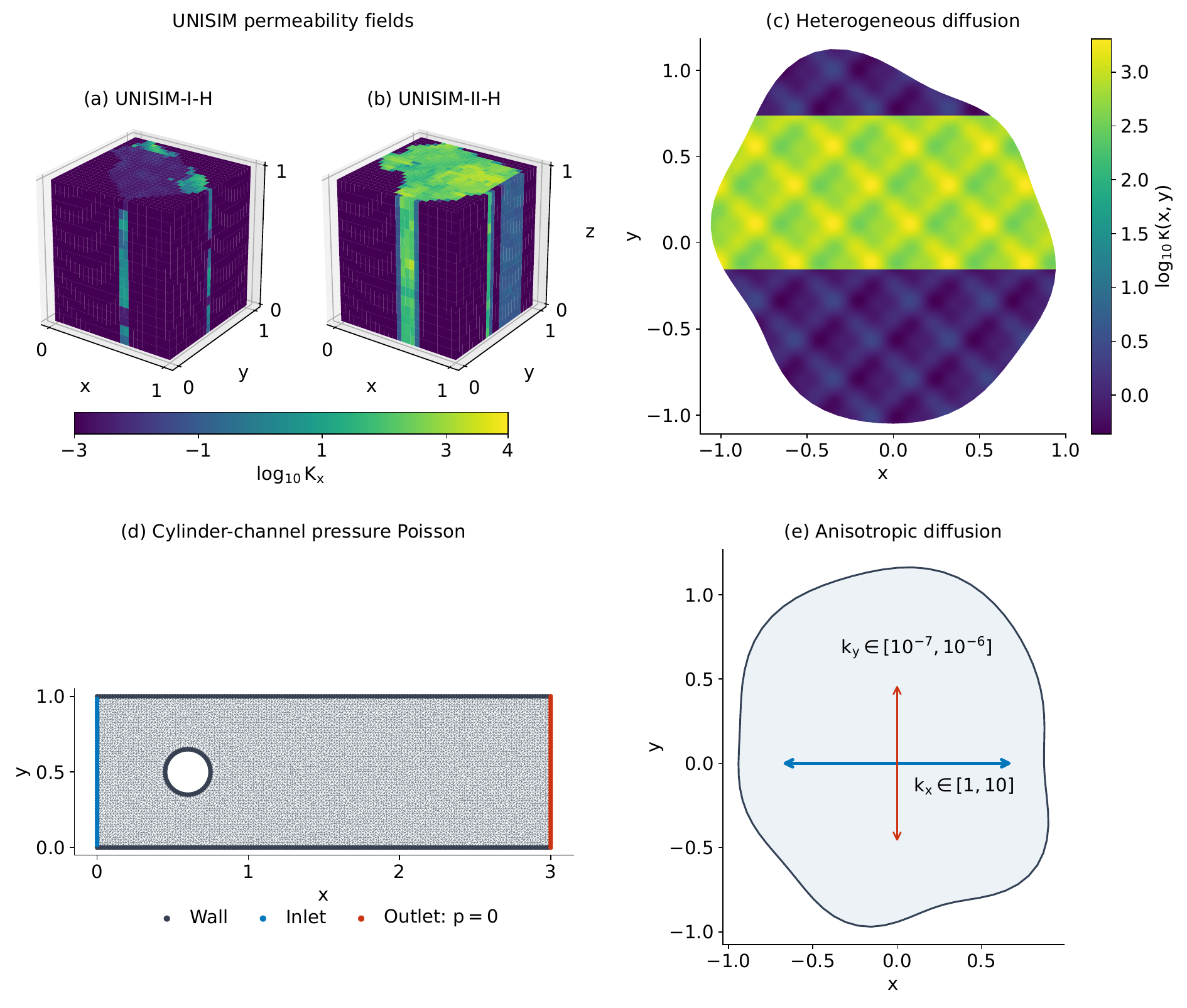}
    \caption{Representative test problems.
    Panels (a,b) show the permeability component $K_x$
    from UNISIM-I-H and UNISIM-II-H, respectively,
    with a shared $\log_{10}K_x$ color scale.
    Panel (c) shows a heterogeneous diffusion coefficient
    field with material interfaces independent of the
    finite element mesh.
    Panel (d) shows the computational mesh for channel flow past
    a circular cylinder. The inlet is on the left boundary, and
    the zero-pressure outlet is on the right boundary.
    Panel (e) shows an anisotropic diffusion domain
    and coefficient ranges. The arrows indicate the
    principal~directions~only.}
    \label{fig:test-problems}
\end{figure}

For each problem class, we split 1000 matrices into 800 training,
100 validation, and 100 test matrices using a random seed of 42. For
reservoir diffusion, we stratify the split by data source so that
each of the two ensembles contributes 400 training, 50 validation,
and 50 test instances.
We partition the data by matrix or by underlying physical instance,
keeping all right-hand sides associated with a given instance in the
same subset. We use the same partition in all comparisons. We select
the model and its hyperparameters on the validation set and reserve
the test set for the final evaluation.

For reservoir diffusion and the pressure Poisson problem, the
geometry and mesh are fixed within each dataset, so the test sets
assess performance on unseen coefficient realizations and parameter
values. For anisotropic and heterogeneous diffusion, we sample both
the domain geometry and the diffusion coefficients. These test sets
assess generalization to previously unseen combinations of
geometries and coefficients drawn from the training distributions.

\subsubsection{Reservoir diffusion}
On the unit cube $\Omega=(0,1)^3$, we consider
\begin{equation}
    \begin{aligned}
        -\nabla\cdot(K(\boldsymbol x)\nabla u)
        &=f
        &&\text{in }\Omega,
        \qquad
        K=\operatorname{diag}(K_x,K_y,K_z),\\
        u&=0
        &&\text{on }\{x=0\}\cup\{x=1\},\\
        \boldsymbol n\cdot K\nabla u&=0
        &&\text{on the remaining faces}.
    \end{aligned}
    \label{eq:multiscale-problem}
\end{equation}
The directional permeability fields are obtained from
the petrophysical uncertainty datasets of the public
UNISIM-I-H and UNISIM-II-H reservoir
benchmarks~\cite{avansi2016simultaneous,unisimIH,unisimIIH}.
We use 500 realizations from each source. For each realization, we
retain the full spatial extent, impose a lower bound of $10^{-3}$ on
each permeability component, and resample the fields in log space
onto a common grid on the unit cube.
We use tetrahedral $P_1$ finite elements with an
elementwise constant permeability tensor.
Eliminating the prescribed Dirichlet degrees of freedom
gives matrices of order $n=10000$.
Figure~\ref{fig:test-problems} shows representative
$K_x$ fields from the two sources in panels~(a) and~(b).

\subsubsection{Flow pressure Poisson problem}
Following~\cite{li2023learning}, we take the computational domain to
be
\begin{equation}
    \Omega=
    \bigl((0,3)\times(0,1)\bigr)
    \setminus\overline{B_{0.15}((0.6,0.5))},
    \label{eq:flow-poisson-domain}
\end{equation}
where $B_r(\boldsymbol c)$ is the disk of radius $r$
centered at $\boldsymbol c$.
We construct the pressure subproblem associated with
a velocity projection:
\begin{equation}
    \begin{aligned}
        -\nabla\cdot(\rho^{-1}\nabla p)
        &=-\frac{\nabla\cdot\boldsymbol u^*}{\Delta t}
        &&\text{in }\Omega,\\
        p&=0
        &&\text{on }\Gamma_{\mathrm{out}},\\
        \boldsymbol n\cdot\rho^{-1}\nabla p&=0
        &&\text{on }
        \partial\Omega\setminus\Gamma_{\mathrm{out}},
    \end{aligned}
    \label{eq:flow-poisson-problem}
\end{equation}
where $\Gamma_{\mathrm{out}}=\{3\}\times(0,1)$.
The left boundary serves as the inlet. We impose homogeneous Neumann
conditions on the pressure at the inlet, along the channel walls,
and on the cylinder surface.
The prescribed tentative velocity $\boldsymbol u^*$
combines a parabolic channel profile with random smooth
perturbations and vanishes on the channel walls and
cylinder surface.

The elementwise density is
\begin{equation}
    \rho_T=\rho_0\chi_\rho^{w_T},
    \qquad w_T\in[0,1],
    \label{eq:flow-density-field}
\end{equation}
where $w_T$ is obtained from a normalized random smooth
field.
The parameters $\rho_0\in[0.5,2]$,
$\chi_\rho\in[1,10]$,
$\Delta t\in[10^{-3},10^{-2}]$, and the inlet velocity
scale $U\in[0.5,2]$ are sampled log-uniformly.
We use the same triangular mesh and boundary partition for all
samples. Discretization with $P_1$ finite elements gives $n=10107$.
The density field affects the matrix, whereas $\Delta t$, $U$, and
the velocity perturbations affect the right-hand side. We consider
the pressure systems in isolation, with the tentative velocities
prescribed.
Panel~(d) of Figure~\ref{fig:test-problems} shows the channel mesh.

\subsubsection{Anisotropic diffusion}
On a randomly generated star-shaped domain, we consider
\begin{equation}
    -\nabla\cdot(K\nabla u)=f,
    \qquad K=\operatorname{diag}(k_x,k_y),
    \qquad u|_{\partial\Omega}=0.
    \label{eq:anisotropy-problem}
\end{equation}
The tensor is spatially constant and aligned with the
coordinate axes, with
$k_x\sim\mathcal U(1,10)$ and
$k_y\sim\mathcal U(10^{-7},10^{-6})$.
Thus, $k_x/k_y\in[10^6,10^8]$.
The domain boundary is generated from the radial function
\begin{equation}
    R(\varphi)=1+
    \sum_{j=1}^{6}
    \left(
        a_j\cos(j\varphi)+b_j\sin(j\varphi)
    \right),
    \qquad
    a_j,b_j\sim\mathcal U(-0.15/j,0.15/j).
    \label{eq:random-star-boundary}
\end{equation}
We generate the domain and its triangular mesh independently for
each sample. We use continuous $P_2$ finite elements and impose
homogeneous Dirichlet conditions on the entire boundary. The orders
of the original test matrices range from $9\,773$ to $11\,567$.
Panel~(e) of Figure~\ref{fig:test-problems} illustrates a
representative domain and the principal diffusion
directions.

\subsubsection{Heterogeneous diffusion}
On a randomly generated star-shaped domain, we solve
\begin{equation}
    -\nabla\cdot(\kappa(\boldsymbol x)\nabla u)=1,
    \qquad u|_{\partial\Omega}=0.
    \label{eq:heterogeneous-problem}
\end{equation}
We model coarse material jumps and oscillations at two finer
scales by setting
\begin{equation}
    \begin{aligned}
        \kappa(\boldsymbol x)
        &=\kappa_0\chi^{I_0(\boldsymbol x)}
        \exp\!\left(
            \beta_1z_1(\boldsymbol x)
            +\beta_2z_2(\boldsymbol x)
        \right),\\
        z_s(x,y)
        &=\sin(2\pi x/\ell_s+\phi_{sx})
          \sin(2\pi y/\ell_s+\phi_{sy}),
          \qquad s=1,2.
    \end{aligned}
    \label{eq:heterogeneous-coefficient}
\end{equation}
Let $L$ denote the domain diameter.
The material indicator $I_0$ is constant on square cells
of side length $0.4L$.
We assign each cell the label one with probability 0.4 and require
both materials to be present in the domain.
We set $\kappa_0=1$, $\ell_1=0.2L$, and $\ell_2=0.1L$.
The coarse material contrast $\chi$ is sampled
log-uniformly from $[10^2,10^4]$,
$\beta_1\sim\mathcal U(0.4,0.8)$,
$\beta_2\sim\mathcal U(0.2,0.4)$, and all phases are
sampled uniformly from $[0,2\pi)$.
The oscillations can change the overall contrast of the field.

We use $P_1$ finite elements on a triangular mesh. For elements cut
by material interfaces, we first subdivide the integration regions
along the interfaces and then apply a seven-point quadrature rule
with positive weights.
Panel~(c) of Figure~\ref{fig:test-problems} shows a
representative coefficient field.

\subsection{Numerical results}

We compare unpreconditioned CG with PCG using each of four
preconditioners. These are incomplete Cholesky factorization
(IC)~\cite{lin1999incomplete}, AINV~\cite{benzi1996sparse}, adaptive
FSAI~\cite{kolotilina1993factorized,janna2011adaptive}, and
LearningFSAI. All runs use the same double-precision CG solver on an
NVIDIA A800-SXM4 GPU with 80\,GB of memory.
For each matrix from Section~\ref{subsec:test-problems-datasets},
all methods use a single right-hand side $b=Ax_\star$. We set the
entries of $x_\star$ to one at free degrees of freedom and to zero
at prescribed degrees of freedom. All
methods use a zero initial guess. We count a solve as successful if
the solver reports a relative residual of at most $10^{-12}$ within
$n$ iterations.

For IC, we multiply the diagonal entries by $1.01$ before computing
the zero-fill factorization. For AINV, we use the Bridson algorithm.
For adaptive FSAI, we use the adaptive algorithm in hypre with at most five
steps, at most three new entries per step, and a stopping tolerance
of $10^{-3}$. For LearningFSAI, we perform inference in
single precision with a batch size of one and $\varepsilon=0.003$.

We abbreviate LearningFSAI as LF when comparing variants.
The labels $A$, $A^2$, and $A^3$ denote the original sparsity
pattern, the symbolic two-hop pattern $\Omega_2(A)$, and the
filtered three-hop pattern $\Omega_{3,0.8}(A)$, respectively.
For $A^3$, we retain the strongest $80\%$ of the original
off-diagonal edge pairs before expansion. All variants use
the residual loss. In the suffixes +E and +EP, E denotes the
energy term and P denotes learned pruning.
The default model, \mbox{LF-$A^2$+EP}, combines the two-hop pattern
with the energy term and learned pruning. Including the diagonal,
we target $\operatorname{nnz}(A)$ factor entries for this model
and $\operatorname{nnz}(A^2)$ for \mbox{LF-$A^3$+EP}. The actual counts
depend on the learned gates and the inference threshold. When
reporting results for a single variant, we refer to the default
model as LearningFSAI.

Each test set contains 100 systems.
Tables~\ref{tab:reservoir-results}--\ref{tab:heterogeneous-results}
report averages over the systems each method solves successfully.
With GPU synchronization, we measure total wall-clock time for
setup and one solve per matrix. Setup includes factor
construction and solver initialization. For
LearningFSAI, we include GPU data staging and inference with
GraphSetup. Boldface
indicates the lowest mean iteration count, the shortest mean solve
time, and the shortest mean total time in each table.
The default model solves all 400 systems in the original test sets.
In each of the four problem classes, it has the shortest mean total
time and a shorter mean setup time than adaptive FSAI.

\filbreak
\begingroup
\setlength{\tabcolsep}{3pt}
\renewcommand{\arraystretch}{1.4}
\setlength{\intextsep}{16pt plus 4pt minus 2pt}
\subsubsection{Reservoir diffusion}
\label{subsec:results-reservoir}

\begin{table}[H]
\centering
\caption{Reservoir diffusion on the original mesh. Unpreconditioned CG fails
to meet the convergence criterion for any of the test systems.}
\label{tab:reservoir-results}
\begin{tabular*}{\textwidth}{@{\extracolsep{\fill}}lrrrr@{}}
\toprule
Method & Iterations & Setup (ms) & Solve (ms) & Total (ms) \\
\midrule
CG & -- & -- & -- & -- \\
IC & 159.49 & 3.3125 & 79.1931 & 82.5055 \\
AINV & 1390.16 & 30.4137 & 199.1777 & 229.5914 \\
aFSAI & \textbf{125.11} & 68.4012 & \textbf{17.7295} & 86.1306 \\
\midrule
\mbox{LF-$A$} & 223.86 & 1.9096 & 36.9776 & 38.8872 \\
\mbox{LF-$A$+E} & 199.48 & 1.9717 & 34.3238 & 36.2956 \\
\mbox{LF-$A^2$+E} & 152.26 & 3.2204 & 28.7611 & 31.9814 \\
\mbox{LF-$A^2$+EP} & 158.85 & 2.9442 & 22.7743 & \textbf{25.7185} \\
\mbox{LF-$A^3$+EP} & 147.15 & 5.5818 & 28.7224 & 34.3042 \\
\bottomrule
\end{tabular*}
\end{table}

Table~\ref{tab:reservoir-results} shows how the energy term, pattern
expansion, and pruning affect performance. Adding the energy term to
the model with the original sparsity pattern reduces the mean
iteration count, and expanding the pattern to two hops reduces it
further. Pruning the two-hop pattern increases the mean iteration
count from 152.26 to 158.85 but reduces the mean solve time from
28.7611 to 22.7743\,ms. Adaptive FSAI has
the shortest mean solve time, yet its mean setup time alone exceeds
the mean total time for \mbox{LF-$A^2$+EP}.

\bigskip
\subsubsection{Flow pressure Poisson problem}
\label{subsec:results-flow-poisson}

\begin{table}[H]
\centering
\caption{Flow pressure Poisson problem on the original mesh.}
\label{tab:flow-poisson-results}
\begin{tabular*}{\textwidth}{@{\extracolsep{\fill}}lrrrr@{}}
\toprule
Method & Iterations & Setup (ms) & Solve (ms) & Total (ms) \\
\midrule
CG & 993.07 & 0.1592 & 110.2132 & 110.3723 \\
IC & \textbf{222.76} & 4.7410 & 206.7596 & 211.5006 \\
AINV & 361.73 & 19.1827 & 52.9220 & 72.1047 \\
aFSAI & 242.35 & 55.5278 & 34.8333 & 90.3611 \\
\midrule
\mbox{LF-$A$+E} & 284.72 & 1.3011 & 41.0986 & 42.3997 \\
\mbox{LF-$A^2$+EP} & 231.08 & 1.7168 & \textbf{33.3111} & \textbf{35.0280} \\
\bottomrule
\end{tabular*}
\end{table}

As Table~\ref{tab:flow-poisson-results} shows, IC requires the
fewest iterations on average but has the longest mean solve time.
The pruned two-hop model has the shortest mean solve time. Its
shorter setup time accounts for most of the reduction in mean total
time relative to adaptive FSAI.

\filbreak
\begingroup
\setlength{\intextsep}{22pt plus 6pt minus 2pt}
\setlength{\parskip}{3pt plus 1pt}
\subsubsection{Anisotropic diffusion}
\label{subsec:results-anisotropy}

\begin{table}[H]
\centering
\caption{Anisotropic diffusion on the original meshes.}
\label{tab:anisotropy-results}
\begin{tabular*}{\textwidth}{@{\extracolsep{\fill}}lrrrr@{}}
\toprule
Method & Iterations & Setup (ms) & Solve (ms) & Total (ms) \\
\midrule
CG & 1190.92 & 0.1607 & 128.7913 & 128.9520 \\
IC & 655.48 & 9.3895 & 1105.7810 & 1115.1705 \\
AINV & 253.37 & 101.5539 & 36.4770 & 138.0309 \\
aFSAI & \textbf{188.01} & 86.6084 & \textbf{26.6041} & 113.2125 \\
\midrule
\mbox{LF-$A$+E} & 368.34 & 1.6964 & 53.9155 & 55.6118 \\
\mbox{LF-$A^2$+EP} & 256.06 & 2.8586 & 37.1426 & \textbf{40.0012} \\
\bottomrule
\end{tabular*}
\end{table}

For anisotropic diffusion, adaptive FSAI has the shortest mean solve
time, whereas the pruned two-hop model has the shortest mean total
time (Table~\ref{tab:anisotropy-results}). We attribute the
relatively long setup time for AINV to the larger number of nonzero
entries it retains under strong anisotropy.

\bigskip
\subsubsection{Heterogeneous diffusion}
\label{subsec:results-heterogeneous}

\begin{table}[H]
\centering
\caption{Heterogeneous diffusion on the original mesh. The averages for CG
are based on the 30 systems for which it converges.}
\label{tab:heterogeneous-results}
\begin{tabular*}{\textwidth}{@{\extracolsep{\fill}}lrrrr@{}}
\toprule
Method & Iterations & Setup (ms) & Solve (ms) & Total (ms) \\
\midrule
CG & 7179.40 & 0.1473 & 775.4062 & 775.5535 \\
IC & \textbf{107.56} & 7.2277 & 168.0466 & 175.2743 \\
AINV & 999.94 & 16.4896 & 143.2507 & 159.7404 \\
aFSAI & 354.70 & 51.6468 & 49.9270 & 101.5739 \\
\midrule
\mbox{LF-$A$+E} & 248.29 & 1.2834 & 36.7132 & 37.9966 \\
\mbox{LF-$A^2$+EP} & 170.79 & 1.7088 & \textbf{25.0366} & \textbf{26.7454} \\
\bottomrule
\end{tabular*}
\end{table}

As shown in Table~\ref{tab:heterogeneous-results}, both the mean
setup time and the mean solve time are shorter for
\mbox{LF-$A^2$+EP} than for adaptive FSAI. IC requires fewer
iterations on average but incurs a higher cost per iteration.

\bigskip
\subsubsection{Spectral condition numbers}
\label{subsec:condition-numbers}

For each of the 400 original matrices, we estimate the condition
number $\kappa(\mathcal B)$ in \eqref{eq:cg-estimate} from the
smallest and largest eigenvalues of a symmetric matrix similar to
$\mathcal B$. We use the computed factors in double precision and
set $M=I_n$ for CG.

\filbreak
\begin{figure}[H]
\centering
\includegraphics[width=\textwidth]{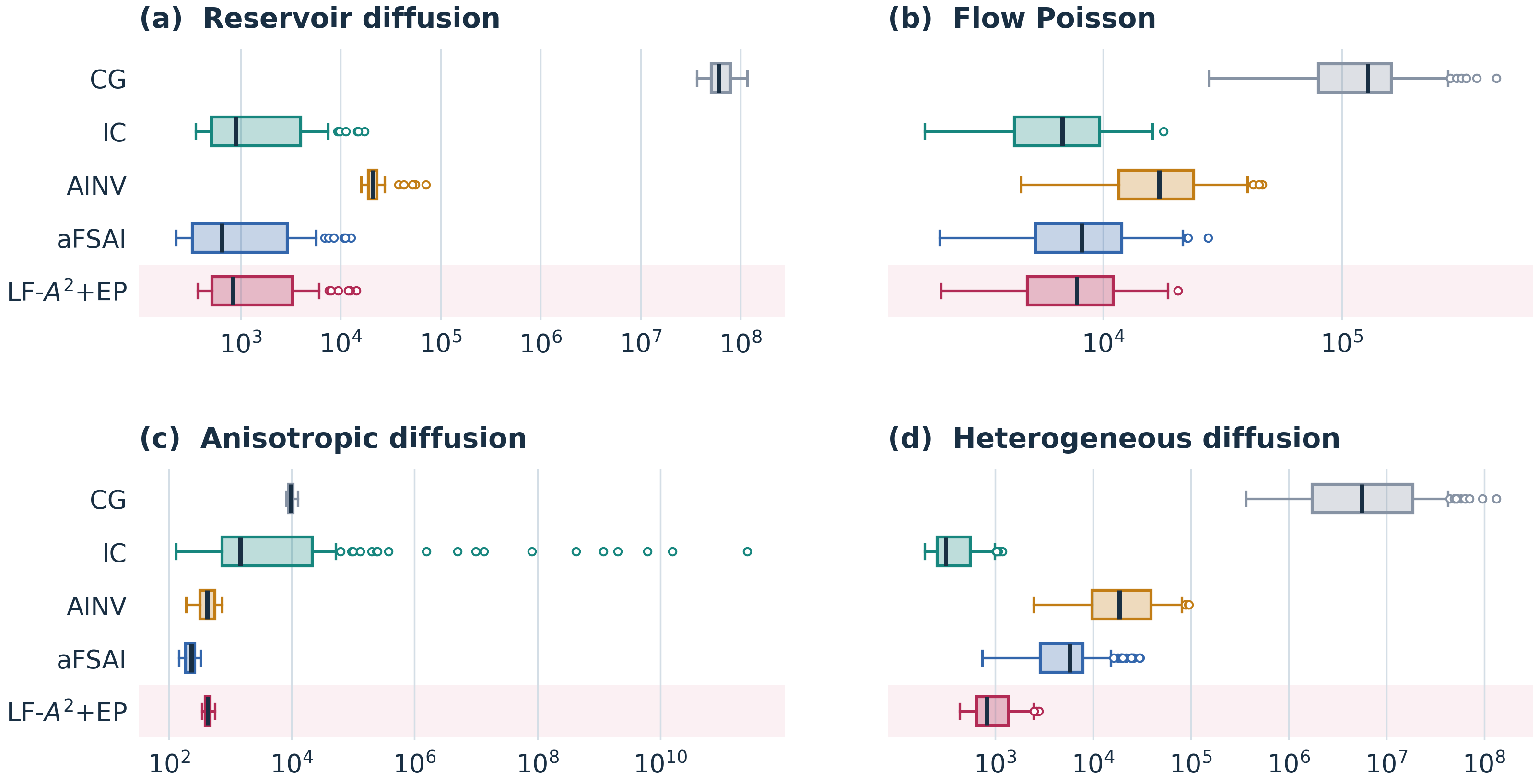}
\caption{Spectral condition numbers on the original test sets. Each
horizontal axis uses a logarithmic scale. Each box extends from the
first to the third quartile, with a line marking the median. The
whiskers extend to the most extreme observations within $1.5$
interquartile ranges of the respective ends of the box. Circles
denote observations beyond the whiskers.}
\label{fig:condition-boxplots}
\end{figure}

\begin{samepage}
In Figure~\ref{fig:condition-boxplots}, adaptive FSAI yields the
lowest median condition number for reservoir and anisotropic
diffusion, whereas IC yields the lowest median for the pressure
Poisson problem and heterogeneous diffusion.
In a matrix-by-matrix
comparison, LearningFSAI yields a smaller condition number than
adaptive FSAI for 170 of the 400 matrices, most of them from the
pressure Poisson and heterogeneous diffusion problems.
For reservoir diffusion, adaptive FSAI has both the lowest median
condition number and the shortest mean solve time. LearningFSAI
nevertheless has a shorter mean total time because its setup takes
less time.
\par\end{samepage}

\bigskip
\subsection{Out-of-distribution generalization}
\label{sec:ood-results}

We train LearningFSAI once for each problem class. With the network
parameters held fixed, we predict a new factor for each matrix.
We vary the mesh resolution and the input distribution in separate
tests. Each test comprises 100 systems and uses the same stopping
criterion and right-hand side construction as the original tests.

\bigskip
\subsubsection{Cross-mesh generalization}
\label{subsec:cross-mesh}

Keeping the geometry and physical parameters fixed, we refine each
test mesh to nominal mesh sizes $h/\sqrt{2}$ and $h/2$ and
reassemble the system at each level.
For reservoir diffusion, we
interpolate the log-permeability components onto the finer grids.
The system order increases from $10\,000$ on the original mesh to
$27\,720$ and $77\,469$ on the two refined meshes, respectively.

\filbreak
\begin{figure}[!htbp]
\centering
\includegraphics[width=\textwidth]{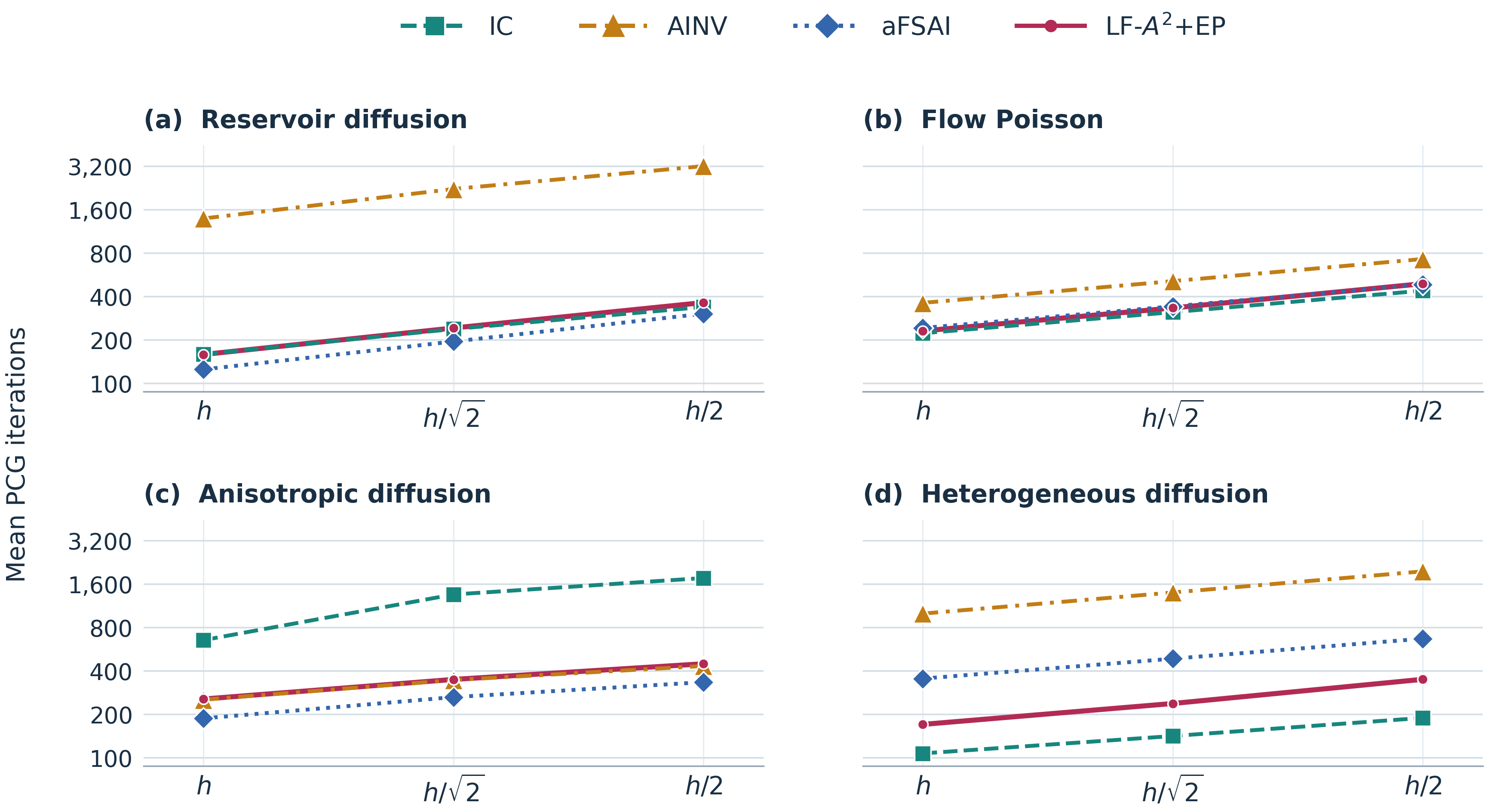}
\caption{Mean PCG iteration counts for the four problem classes at
mesh sizes $h$, $h/\sqrt{2}$, and~$h/2$. Each point represents the
mean over successful solves for the corresponding method and mesh
size. The vertical axis is logarithmic.}
\label{fig:cross-mesh}
\end{figure}

Figure~\ref{fig:cross-mesh} shows that the mean iteration count
increases with mesh refinement for all four methods. Without
retraining, LearningFSAI solves all 800 systems on the refined
meshes. The mean iteration counts for LearningFSAI and the classical
preconditioners follow similar trends, indicating that the learned
operator generalizes well to the finer meshes tested.
At both refinement levels, LearningFSAI requires fewer iterations on average
than adaptive FSAI for heterogeneous diffusion and more for
reservoir and anisotropic diffusion. The two methods have similar
mean iteration counts for the pressure Poisson~problem.

\bigskip
\subsubsection{Changes in the input distribution}
\label{subsec:cross-domain}

At the original mesh size, we change the input distribution for each
of the three two-dimensional problems. For the pressure Poisson
problem, we map $\rho_0\in[0.5,2]$ to
$\rho_0'=100^{\log(2\rho_0)/\log 4}\in[1,100]$ while keeping the
mesh, boundary partition, and density contrast fixed. This
transformation scales the stiffness matrix on the free degrees of
freedom by $\rho_0/\rho_0'$, allowing us to test sensitivity to
scaling while preserving the spatial pattern of the coefficient.

For each of the two diffusion problems, we generate 100 new
star-shaped domains and increase the amplitude of the radial
perturbations from $0.15$ to $0.35$. For anisotropic diffusion, we
also shift the sampling interval for $k_y$ to $[10^{-8},10^{-7}]$,
so that $k_x/k_y\in[10^7,10^9]$. For heterogeneous diffusion, we vary
the material layout across domains and sample $\chi$ log-uniformly
on $[10^3,10^5]$. The material cell size and the two wavelengths
vary uniformly within $10\%$ of $0.3L$, $0.2L$, and $0.1L$,
respectively, with $\beta_1\in[0.8,1.2]$ and $\beta_2\in[0.4,0.8]$.

\endgroup
\filbreak
\begin{table}[!htbp]
\centering
\caption{Mean PCG iteration counts on the original and shifted test sets.
Boldface indicates the lowest mean in each row.}
\label{tab:cross-domain}
\begin{tabular*}{\textwidth}{@{\extracolsep{\fill}}llrrrr@{\hspace{5pt}}}
\toprule
Problem & Test set & IC & AINV & aFSAI & LF-$A^2$+EP \\
\midrule
\multirow{2}{*}{Flow Poisson}
 & Original & \textbf{222.76} & 361.73 & 242.35 & 231.08 \\
 & Shifted & \textbf{222.75} & 361.73 & 242.34 & 231.28 \\
\addlinespace[4pt]
\multirow{2}{*}{Anisotropic diffusion}
 & Original & 655.48 & 253.37 & \textbf{188.01} & 256.06 \\
 & Shifted & 460.91 & 366.77 & \textbf{216.52} & 314.72 \\
\addlinespace[4pt]
\multirow{2}{*}{Heterogeneous diffusion}
 & Original & \textbf{107.56} & 999.94 & 354.70 & 170.79 \\
 & Shifted & \textbf{119.22} & 1970.44 & 482.28 & 232.74 \\
\bottomrule
\end{tabular*}
\end{table}

\begin{samepage}
Table~\ref{tab:cross-domain} shows that rescaling the density has
little effect on the mean iteration counts. When we retain the
original network weights, the mean iteration count for LearningFSAI
increases under the distribution shift for both diffusion problems.
LearningFSAI still requires fewer iterations on average than
adaptive FSAI for heterogeneous diffusion, whereas adaptive FSAI has
the lowest mean iteration count for anisotropic diffusion. Overall,
the changes in the mean iteration count for LearningFSAI are broadly
consistent with those for AINV and adaptive FSAI. These results
suggest that the learned operator generalizes well under the
distribution shifts considered here.
\par\end{samepage}

\medskip
\subsubsection{Total time on jointly solved systems}

For each test set, we compare mean total times only over systems for
which PCG converges with all four preconditioners.

\begin{table}[!htbp]
\centering
\caption{Speedup of LearningFSAI on systems solved with all four
preconditioners. Each entry is the smallest mean total time among
the classical methods divided by the mean total time for
LearningFSAI. The tests with shifted input distributions use the
original mesh size $h$.}
\label{tab:shared-times}
\begin{tabular*}{\textwidth}{@{\extracolsep{\fill}}llrrrr@{}}
\toprule
Problem & Baseline & $h$ & $h/\sqrt{2}$ & $h/2$ & Shifted \\
\midrule
Reservoir diffusion & IC & 3.21 & 3.13 & 4.02 & -- \\
Flow Poisson & AINV & 2.06 & 2.26 & 2.21 & 1.73 \\
Anisotropic diffusion & aFSAI & 2.83 & 3.03 & 3.66 & 2.01 \\
Heterogeneous diffusion & aFSAI & 3.80 & 4.05 & 3.93 & 3.25 \\
\bottomrule
\end{tabular*}
\end{table}

On each of the 15 subsets of jointly solved systems in
Table~\ref{tab:shared-times}, LearningFSAI has the shortest mean
total time for setup and one solve. Relative to the fastest
classical method on each subset, the speedup ranges from $1.73$ for
the pressure Poisson problem with rescaled density to $4.05$ for
heterogeneous diffusion at $h/\sqrt{2}$.

\endgroup
\clearpage
\section{Conclusions and future work}
\label{sec:conclusions}

\subsection{Main conclusions}
\label{subsec:main-conclusions}

We have presented LearningFSAI, a graph neural network that
jointly learns the sparsity pattern and coefficients of a
sparse approximate inverse factor. By selectively retaining
entries from an expanded candidate pattern, LearningFSAI
adapts the factor structure to the input matrix while
controlling the cost of applying the preconditioner.
Our analysis relates the energy-error term in the training
objective to deviations of the eigenvalues of
$A^{1/2}M_\theta A^{1/2}$ from unity and provides a
condition-number bound under uniform control of the
energy error.

The numerical experiments demonstrate the importance of
balancing approximation quality and factor sparsity.
For reservoir diffusion, expanding the candidate pattern
reduces the mean iteration count, while pruning further
reduces the mean solve time despite a slight increase
in the iteration count. On the original test sets for
all four problem classes, the pruned two-hop variant
achieves the shortest mean total time for setup and one
solve, with reductions of $61.2\%$--$73.7\%$ relative
to adaptive FSAI. These gains arise primarily from lower
setup costs, whereas the method with the shortest mean
solve time varies across problem classes.

LearningFSAI also exhibits good generalization across mesh
resolutions and input distributions. Using a single trained
model per problem class, it successfully solves all
$1\,500$ test systems across the original meshes, finer
meshes, and shifted input distributions. The ability to
reuse the same network while adapting the inverse factor
to each matrix makes LearningFSAI particularly attractive
for sequences of related linear systems.

\subsection{Future work}
\label{subsec:future-work}

Nonlinear problems provide a natural setting for reusing the network
weights. If successive Newton steps yield related symmetric positive
definite systems, a network trained once on representative matrices
could construct a preconditioner for each new Jacobian. We plan to compare this approach with methods that reuse or update a
classical preconditioner across Newton steps.

To reduce setup time and intermediate storage, we also plan
to guide candidate expansion with residual or energy information
and impose local sparsity budgets. Training on a broader range of
coefficients, geometries, and discretizations may further
extend the range of systems that one model can handle.

\section{Data availability}
The code and scripts used to generate and analyse the data for this study are publicly available at \url{https://github.com/qczlyb/LearningFSAI.git}. All results presented in this paper can be reproduced using the materials provided in this repository.

\bibliographystyle{siamplain}
\begingroup
\raggedbottom
\interlinepenalty=10000
\bibliography{references}

@book{saad2003iterative,
  author       = {Saad, Yousef},
  title        = {Iterative Methods for Sparse Linear Systems},
  edition      = {2nd},
  publisher    = {SIAM},
  address      = {Philadelphia},
  year         = {2003},
}

@incollection{scott2023sparse,
  author       = {Scott, Jennifer and T{\r{u}}ma, Miroslav},
  title        = {Sparse Approximate Inverse Preconditioners},
  booktitle    = {Algorithms for Sparse Linear Systems},
  chapter      = {11},
  publisher    = {Birkh{\"a}user},
  address      = {Cham},
  year         = {2023},
  pages        = {205--221},
}

@article{grote1997parallel,
  author       = {Grote, Marcus J and Huckle, Thomas},
  title        = {Parallel preconditioning with sparse approximate inverses},
  journal      = {SIAM J. Sci. Comput.},
  volume       = {18},
  number       = {3},
  publisher    = {SIAM},
  year         = {1997},
  pages        = {838--853},
}

@article{kolotilina1993factorized,
  author       = {Kolotilina, L Yu and Yeremin, A Yu},
  title        = {Factorized sparse approximate inverse preconditionings {I}. {T}heory},
  journal      = {SIAM J. Matrix Anal. Appl.},
  volume       = {14},
  number       = {1},
  publisher    = {SIAM},
  year         = {1993},
  pages        = {45--58},
}

@article{kolotilina1999factorized,
  author       = {Kolotilina, L. Yu. and Nikishin, A. A. and Yeremin, A. Yu.},
  title        = {Factorized sparse approximate inverse preconditionings. {IV}: {S}imple approaches to rising efficiency},
  journal      = {Numer. Linear Algebra Appl.},
  volume       = {6},
  number       = {7},
  year         = {1999},
  pages        = {515--531},
}

@article{chow2000priori,
  author       = {Chow, Edmond},
  title        = {A priori sparsity patterns for parallel sparse approximate inverse preconditioners},
  journal      = {SIAM J. Sci. Comput.},
  volume       = {21},
  number       = {5},
  publisher    = {SIAM},
  year         = {2000},
  pages        = {1804--1822},
}

@article{jia2009power,
  author       = {Jia, Zhongxiao and Zhu, Baochen},
  title        = {A power sparse approximate inverse preconditioning procedure for large sparse linear systems},
  journal      = {Numer. Linear Algebra Appl.},
  volume       = {16},
  number       = {4},
  publisher    = {Wiley Online Library},
  year         = {2009},
  pages        = {259--299},
}

@article{jia2017residual,
  author       = {Jia, Zhongxiao and Kang, Wenjie},
  title        = {A residual based sparse approximate inverse preconditioning procedure for large sparse linear systems},
  journal      = {Numer. Linear Algebra Appl.},
  volume       = {24},
  number       = {2},
  publisher    = {Wiley Online Library},
  year         = {2017},
  eid          = {e2080},
}

@article{jia2013robust,
  author       = {Jia, Zhongxiao and Zhang, Qian},
  title        = {Robust dropping criteria for {F-norm} minimization based sparse approximate inverse preconditioning},
  journal      = {BIT Numer. Math.},
  volume       = {53},
  number       = {4},
  publisher    = {Springer},
  year         = {2013},
  pages        = {959--985},
}

@article{janna2011adaptive,
  author       = {Janna, Carlo and Ferronato, Massimiliano},
  title        = {Adaptive pattern research for block {FSAI} preconditioning},
  journal      = {SIAM J. Sci. Comput.},
  volume       = {33},
  number       = {6},
  publisher    = {SIAM},
  year         = {2011},
  pages        = {3357--3380},
}

@article{janna2015fsaipack,
  author       = {Janna, Carlo and Ferronato, Massimiliano and Sartoretto, Flavio and Gambolati, Giuseppe},
  title        = {{FSAIPACK}: {A} software package for high-performance factored sparse approximate inverse preconditioning},
  journal      = {ACM Trans. Math. Software},
  volume       = {41},
  number       = {2},
  publisher    = {ACM, New York, NY, USA},
  year         = {2015},
  eid          = {10},
  pagetotal    = {26},
}

@article{benzi1996sparse,
  author       = {Benzi, Michele and Meyer, Carl D and T{\r{u}}ma, Miroslav},
  title        = {A sparse approximate inverse preconditioner for the conjugate gradient method},
  journal      = {SIAM J. Sci. Comput.},
  volume       = {17},
  number       = {5},
  publisher    = {SIAM},
  year         = {1996},
  pages        = {1135--1149},
}

@article{benzi2000robust,
  author       = {Benzi, Michele and Cullum, Jane K and T{\r{u}}ma, Miroslav},
  title        = {Robust approximate inverse preconditioning for the conjugate gradient method},
  journal      = {SIAM J. Sci. Comput.},
  volume       = {22},
  number       = {4},
  publisher    = {SIAM},
  year         = {2000},
  pages        = {1318--1332},
}

@article{bernaschi2016factored,
  author       = {Bernaschi, Massimo and Bisson, Mauro and Fantozzi, Carlo and Janna, Carlo},
  title        = {A factored sparse approximate inverse preconditioned conjugate gradient solver on graphics processing units},
  journal      = {SIAM J. Sci. Comput.},
  volume       = {38},
  number       = {1},
  publisher    = {SIAM},
  year         = {2016},
  pages        = {C53--C72},
}

@article{bernaschi2019dynamic,
  author       = {Bernaschi, Massimo and Carrozzo, Mauro and Franceschini, Andrea and Janna, Carlo},
  title        = {A dynamic pattern factored sparse approximate inverse preconditioner on graphics processing units},
  journal      = {SIAM J. Sci. Comput.},
  volume       = {41},
  number       = {3},
  publisher    = {SIAM},
  year         = {2019},
  pages        = {C139--C160},
}

@article{gao2022parallel,
  author       = {Gao, Jiaquan and Chu, Xinyue and Wu, Xiaotong and Wang, Jun and He, Guixia},
  title        = {Parallel dynamic sparse approximate inverse preconditioning algorithm on {GPU}},
  journal      = {IEEE Trans. Parallel Distrib. Syst.},
  volume       = {33},
  number       = {12},
  publisher    = {IEEE},
  year         = {2022},
  pages        = {4723--4737},
}

@inproceedings{laut2024extending,
  author       = {Laut, Sergi and Borrell, Ricard and Casas, Marc},
  title        = {Extending sparse patterns to improve inverse preconditioning on {GPU} architectures},
  booktitle    = {Proceedings of the 33rd International Symposium on High-Performance Parallel and Distributed Computing},
  publisher    = {ACM},
  year         = {2024},
  pages        = {200--213},
}

@inproceedings{li2023learning,
  author       = {Li, Yichen and Chen, Peter Yichen and Du, Tao and Matusik, Wojciech},
  title        = {Learning preconditioners for conjugate gradient {PDE} solvers},
  booktitle    = {Proceedings of the 40th International Conference on Machine Learning},
  series       = {Proceedings of Machine Learning Research},
  volume       = {202},
  publisher    = {PMLR},
  year         = {2023},
  pages        = {19425--19439},
  url          = {https://proceedings.mlr.press/v202/li23e.html}
}

@article{hausner2023neural,
  author       = {H{\"a}usner, Paul and {\"O}ktem, Ozan and Sj{\"o}lund, Jens},
  title        = {Neural incomplete factorization: {L}earning preconditioners for the conjugate gradient method},
  journal      = {Trans. Mach. Learn. Res.},
  month        = {September},
  year         = {2024},
  url          = {https://openreview.net/forum?id=FozLrZ3CI5}
}

@inproceedings{rudikov2024neural,
  author       = {Rudikov, Alexander and Fanaskov, Vladimir and Muravleva, Ekaterina and Laevsky, Yuri M and Oseledets, Ivan},
  title        = {Neural operators meet conjugate gradients: {T}he {FCG-NO} method for efficient {PDE} solving},
  booktitle    = {Proceedings of the 41st International Conference on Machine Learning},
  series       = {Proceedings of Machine Learning Research},
  volume       = {235},
  publisher    = {PMLR},
  year         = {2024},
  pages        = {42766--42782},
  url          = {https://proceedings.mlr.press/v235/rudikov24a.html}
}

@inproceedings{li2024generative,
  author       = {Li, Mou and Wang, He and Jimack, Peter K},
  title        = {Generative modeling of sparse approximate inverse preconditioners},
  booktitle    = {Computational Science -- ICCS 2024},
  editor       = {Franco, Leonardo and de Mulatier, Cl{\'e}lia and Paszynski, Maciej and Krzhizhanovskaya, Valeria V. and Dongarra, Jack J. and Sloot, Peter M. A.},
  series       = {Lecture Notes in Comput. Sci.},
  volume       = {14834},
  organization = {Springer},
  address      = {Cham},
  year         = {2024},
  pages        = {378--392},
}

@inproceedings{li2026learning,
  author       = {Li, Zhehao and Lyu, Kangbo and Li, Yixuan and Du, Tao and Liu, Ligang},
  title        = {Learning Sparse Approximate Inverse Preconditioners for Conjugate Gradient Solvers on {GPUs}},
  booktitle    = {Advances in Neural Information Processing Systems},
  volume       = {38},
  publisher    = {Neural Information Processing Systems Foundation},
  year         = {2025},
  pages        = {28664--28686},
}

@misc{brarda2026factored,
  author       = {Brarda, Francesco and Xu, Tianshi and Kalantzis, Vassilis and Li, Rui Peng and Xi, Yuanzhe},
  title        = {{Factored Sparse Approximate Inverse Preconditioning via Spectral Optimization}},
  howpublished = {Preprint},
  year         = {2026},
  eprint       = {2606.22742}
}

@inproceedings{gilmer2017neural,
  author       = {Gilmer, Justin and Schoenholz, Samuel S and Riley, Patrick F and Vinyals, Oriol and Dahl, George E},
  title        = {Neural message passing for quantum chemistry},
  booktitle    = {Proceedings of the 34th International Conference on Machine Learning},
  series       = {Proceedings of Machine Learning Research},
  volume       = {70},
  publisher    = {PMLR},
  year         = {2017},
  pages        = {1263--1272},
  url          = {https://proceedings.mlr.press/v70/gilmer17a.html}
}

@inproceedings{louizos2018learning,
  author       = {Christos Louizos and Max Welling and Diederik P. Kingma},
  title        = {Learning Sparse Neural Networks through {$L_0$} Regularization},
  booktitle    = {Proceedings of the 6th International Conference on Learning Representations},
  year         = {2018},
  url          = {https://openreview.net/forum?id=H1Y8hhg0b}
}

@inproceedings{maddison2017the,
  author       = {Chris J. Maddison and Andriy Mnih and Yee Whye Teh},
  title        = {The {Concrete} Distribution: {A} Continuous Relaxation of Discrete Random Variables},
  booktitle    = {Proceedings of the 5th International Conference on Learning Representations},
  year         = {2017},
  url          = {https://openreview.net/forum?id=S1jE5L5gl}
}

@article{avron2011randomized,
  author       = {Avron, Haim and Toledo, Sivan},
  title        = {Randomized algorithms for estimating the trace of an implicit symmetric positive semi-definite matrix},
  journal      = {J. ACM},
  volume       = {58},
  number       = {2},
  publisher    = {ACM, New York, NY, USA},
  year         = {2011},
  eid          = {8},
  pagetotal    = {34},
}

@article{avansi2016simultaneous,
  author       = {Avansi, Guilherme Daniel and Maschio, C{\'e}lio and Schiozer, Denis Jos{\'e}},
  title        = {Simultaneous history-matching approach by use of reservoir-characterization and reservoir-simulation studies},
  journal      = {SPE Reserv. Eval. Engrg.},
  volume       = {19},
  number       = {04},
  publisher    = {SPE},
  year         = {2016},
  pages        = {694--712},
}

@article{janna2015use,
  author       = {Janna, Carlo and Ferronato, Massimiliano and Gambolati, Giuseppe},
  title        = {The use of supernodes in factored sparse approximate inverse preconditioning},
  journal      = {SIAM J. Sci. Comput.},
  volume       = {37},
  number       = {1},
  publisher    = {SIAM},
  year         = {2015},
  pages        = {C72--C94},
}

@article{benzi2000orderings,
  author       = {Benzi, Michele and T{\r{u}}ma, Miroslav},
  title        = {Orderings for factorized sparse approximate inverse preconditioners},
  journal      = {SIAM J. Sci. Comput.},
  volume       = {21},
  number       = {5},
  publisher    = {SIAM},
  year         = {2000},
  pages        = {1851--1868},
}

@article{carson2023mixed,
  author       = {Carson, Erin and Khan, Noaman},
  title        = {Mixed precision iterative refinement with sparse approximate inverse preconditioning},
  journal      = {SIAM J. Sci. Comput.},
  volume       = {45},
  number       = {3},
  publisher    = {SIAM},
  year         = {2023},
  pages        = {C131--C153},
}

@inproceedings{chen2025graph,
  author       = {Chen, Jie},
  title        = {Graph neural preconditioners for iterative solutions of sparse linear systems},
  booktitle    = {Proceedings of the 13th International Conference on Learning Representations},
  year         = {2025},
  pages        = {23942--23967},
  url          = {https://proceedings.iclr.cc/paper_files/paper/2025/hash/3bb7e33e4da1fd19ebc6f0899e45a9dc-Abstract-Conference.html}
}

@inproceedings{hausner2024learning,
  author       = {Paul H{\"a}usner and Aleix Nieto Juscafresa and Jens Sj{\"o}lund},
  title        = {Learning incomplete factorization preconditioners for {GMRES}},
  booktitle    = {Proceedings of the 6th Northern Lights Deep Learning Conference (NLDL)},
  series       = {Proceedings of Machine Learning Research},
  volume       = {265},
  publisher    = {PMLR},
  year         = {2025},
  pages        = {85--99},
  url          = {https://proceedings.mlr.press/v265/hausner25a.html}
}

@article{xiong2026generating,
  author       = {Xiong, Hantao and Wang, Haotian and Liu, Chubo and Yang, Wangdong and Li, Kenli and Casas, Marc},
  title        = {Generating Sparsity Patterns for Inverse Preconditioning on {SIMD} Architectures},
  journal      = {IEEE Trans. Comput.},
  volume       = {75},
  number       = {9},
  publisher    = {IEEE},
  year         = {2026},
  pages        = {3169--3181},
}

@inproceedings{ma2025sparsified,
  author       = {Ma, Da and Ahmad, Khalid and Cheshmi, Kazem and Sundar, Hari and Hall, Mary},
  title        = {Sparsified Preconditioned Conjugate Gradient Solver on {GPUs}},
  booktitle    = {Proceedings of the International Conference for High Performance Computing, Networking, Storage and Analysis},
  publisher    = {ACM},
  year         = {2025},
  pages        = {602--616},
}

@article{bridson1999ordering,
  author       = {Bridson, Robert and Tang, Wei-Pai},
  title        = {Ordering, anisotropy, and factored sparse approximate inverses},
  journal      = {SIAM J. Sci. Comput.},
  volume       = {21},
  number       = {3},
  publisher    = {SIAM},
  year         = {1999},
  pages        = {867--882},
}

@article{trifonov2026learning,
  author       = {Trifonov, Vladislav and Rudikov, Alexander and Iliev, Oleg and Laevsky, Yuri M and Oseledets, Ivan and Muravleva, Ekaterina},
  title        = {Learning from linear algebra: {A} graph neural network approach to preconditioner design for conjugate gradient solvers},
  journal      = {Comput. Methods Appl. Math.},
  volume       = {26},
  number       = {2},
  publisher    = {De Gruyter},
  year         = {2026},
  pages        = {267--284},
}

@inproceedings{liu2016synchronization,
  author       = {Liu, Weifeng and Li, Ang and Hogg, Jonathan and Duff, Iain S and Vinter, Brian},
  title        = {A synchronization-free algorithm for parallel sparse triangular solves},
  booktitle    = {Euro-Par 2016: Parallel Processing},
  editor       = {Dutot, Pierre-Fran{\c{c}}ois and Trystram, Denis},
  series       = {Lecture Notes in Comput. Sci.},
  volume       = {9833},
  organization = {Springer},
  address      = {Cham},
  year         = {2016},
  pages        = {617--630},
}

@article{kopanicakova2025deeponet,
  author       = {Kopani{\v{c}}{\'a}kov{\'a}, Alena and Karniadakis, George Em},
  title        = {{DeepONet} based preconditioning strategies for solving parametric linear systems of equations},
  journal      = {SIAM J. Sci. Comput.},
  volume       = {47},
  number       = {1},
  year         = {2025},
  pages        = {C151--C181},
}

@article{zhang2024blending,
  author       = {Zhang, Enrui and Kahana, Adar and Kopani{\v{c}}{\'a}kov{\'a}, Alena and Turkel, Eli and Ranade, Rishikesh and Pathak, Jay and Karniadakis, George Em},
  title        = {Blending neural operators and relaxation methods in {PDE} numerical solvers},
  journal      = {Nat. Mach. Intell.},
  volume       = {6},
  number       = {11},
  year         = {2024},
  pages        = {1303--1313},
}

@article{kaporin1994new,
  author       = {Kaporin, Igor E},
  title        = {New convergence results and preconditioning strategies for the conjugate gradient method},
  journal      = {Numer. Linear Algebra Appl.},
  volume       = {1},
  number       = {2},
  publisher    = {Wiley Online Library},
  year         = {1994},
  pages        = {179--210},
}

@article{lin1999incomplete,
  author       = {Lin, Chih-Jen and Mor{\'e}, Jorge J},
  title        = {Incomplete {Cholesky} factorizations with limited memory},
  journal      = {SIAM J. Sci. Comput.},
  volume       = {21},
  number       = {1},
  publisher    = {SIAM},
  year         = {1999},
  pages        = {24--45},
}

@article{xu2017algebraic,
  author       = {Xu, Jinchao and Zikatanov, Ludmil},
  title        = {Algebraic multigrid methods},
  journal      = {Acta Numer.},
  volume       = {26},
  publisher    = {Cambridge University Press},
  year         = {2017},
  pages        = {591--721},
}

@inproceedings{bell2009implementing,
  author       = {Bell, Nathan and Garland, Michael},
  title        = {Implementing sparse matrix-vector multiplication on throughput-oriented processors},
  booktitle    = {Proceedings of the Conference on High Performance Computing Networking, Storage and Analysis},
  publisher    = {ACM},
  year         = {2009},
  pages        = {1--11},
}

@misc{unisimIH,
  author       = {{UNISIM-CEPETRO-Unicamp}},
  title        = {{{UNISIM-I-H}: Case Study for History Matching}},
  howpublished = {Petrophysical uncertainty dataset},
  year         = {2013},
  url          = {https://www.unisim.cepetro.unicamp.br/benchmarks/en/unisim-i/unisim-i-h},
  urldate      = {December 24, 2026}
}

@misc{unisimIIH,
  author       = {{UNISIM-CEPETRO-Unicamp}},
  title        = {{{UNISIM-II-H}: Case Study for Uncertainty Reduction}},
  howpublished = {Petrophysical uncertainty dataset},
  year         = {2018},
  url          = {https://www.unisim.cepetro.unicamp.br/benchmarks/en/unisim-ii/unisim-ii-h},
  urldate      = {December 24, 2026}
}
\endgroup
\end{document}